\documentclass[11pt]{amsart}
\usepackage[margin=1.1in]{geometry}
\usepackage{amsmath,amssymb,amsthm,mathtools,enumitem,booktabs}
\usepackage[hidelinks]{hyperref}
\newtheorem{theorem}{Theorem}
\newtheorem{proposition}[theorem]{Proposition}
\newtheorem{lemma}[theorem]{Lemma}

\theoremstyle{definition}

\theoremstyle{remark}
\newtheorem{remark}[theorem]{Remark}
\numberwithin{equation}{section}

\newcommand{\E}{\mathbb{E}}
\renewcommand{\Pr}{\mathbb{P}}
\newcommand{\cO}{\mathcal{O}}
\newcommand{\cF}{\mathcal{F}}
\newcommand{\Ff}{\mathsf{F}}
\newcommand{\cE}{\mathcal{E}}
\newcommand{\Dkl}{D}
\newcommand{\one}{\mathbf 1}
\newcommand{\eps}{\varepsilon}
\newcommand{\Pcl}{P_{\mathrm{cl}}}
\newcommand{\Erow}{\mathcal{E}_{\mathrm{row}}}
\DeclareMathOperator{\sgn}{sgn}
\DeclareMathOperator{\tr}{tr}

\title[Cutoff for random slice turns on the labelled Rubik's cube]{Total variation cutoff for random slice turns\\ on the labelled Rubik's cube}

\author{Bob Hough}

\begin{document}

\begin{abstract}
Consider the $n\times n\times n$ cube in which every sticker carries its own label, scrambled by independent signed quarter turns of single slices. For the uniform choice among the $6n$ moves we prove total variation cutoff at
\[
t_{\mathrm{mix}}=\frac{\log(24!/2)}{4}\,\frac{n^2}{\log n}\bigl(1+O(\log\log n/\log n)\bigr),
\]
for both parities of $n$. The constant is exactly what counting words forces: a random word supplies $\log(6n)$ nats per step and the group has $\tfrac14\log(24!/2)\,n^2+O(n)$ nats. When the frequency of outer (face) turns is allowed to vary, a second mechanism competes: the relative permutation of two centre orbits is randomized only by faces, at rate $\log(23/15)$ per face, and the cutoff location is the larger of the two times. Conditioning on the face calendar separates the mechanisms and yields a Gaussian profile when faces dominate. Forbidding the middle slices of an odd cube changes the face constant. The upper bound rests on a conditional entropy inequality for one row of centre pairs, a timing estimate that extracts the entropy hidden in the arrival times of turns, and a single truncation of the path measure that controls all projections on sparse pair graphs simultaneously. Finite group and character calculations enter as exact, replayable computations.
\end{abstract}

\maketitle
\tableofcontents

\section{Introduction}\label{sec:intro}

\subsection{The walk}
Fix $n\ge 4$. Every sticker of the $n\times n\times n$ cube is distinguished by its initial position and outward normal; there is no further orientation mark on a sticker, and in particular two centre stickers of the same colour are told apart. A \emph{move} rotates one of the $n$ layers perpendicular to one of the three axes by $\pm\pi/2$, so there are $6n$ moves. Let $G_n$ be the group they generate and $\pi$ the uniform measure on $G_n$. In continuous time each move rings at rate $1/(6n)$; write $X_t$ for the state at time $t$ started at the identity, and
\[
d(t)=\tfrac12\sum_{g\in G_n}\bigl|\Pr(X_t=g)-\pi(g)\bigr|,\qquad t_x=\inf\{t\ge0:d(t)\le x\}\quad(0<x<1).
\]
All logarithms are natural. Throughout,
\[
a=\tfrac{24!}{2},\qquad L=\log a=54.0916\ldots,\qquad \gamma=\log\tfrac{23}{15},\qquad c_*=\gamma^{-1}.
\]

\begin{theorem}[Uniform slice turns]\label{thm:uniform}
For either parity of $n$ and every fixed $0<x<1$,
\[
t_x=\frac{L}{4}\,\frac{n^2}{\log n}+O_x\!\left(\frac{n^2\log\log n}{(\log n)^2}\right).
\]
The same holds in discrete time, with the uniform measure on the parity class accessible at each step as the target.
\end{theorem}

The numerical constant is $L/4=13.52289555\ldots$. The factor $\tfrac14$ arises because there are about $n^2/8$ unordered pairs of nonzero depths and two $24$-point centre orbits per pair; see \S\ref{sec:group}.

\subsection{Varying the face rate}
Write $n=2N+2+\epsilon$ with $\epsilon\in\{0,1\}$. An \emph{outer slice} (face) is one of the six boundary layers; the others are \emph{inner}. Choose an outer slice with probability $p=p_N\in(0,1)$ and an inner slice otherwise, uniformly within each family. Set
\[
m=N+\tfrac{\epsilon}{2},\qquad r=\frac{mp}{1-p},\qquad T=\frac{t}{m+r}.
\]
In \emph{class time} $T$ each of the $N$ nonzero inner magnitudes turns at total rate one (its twelve signed letters each at rate $\tfrac1{12}$), the middle layers of an odd cube have aggregate rate $\tfrac12$, and faces have aggregate rate $r$. The uniform walk is $p=2/n$, $r=1$. We also write
\[
\ell=\log N,\qquad A=\frac{N}{\ell},\qquad h=\frac{N}{\ell^2},\qquad w=\Bigl(h+\frac1r\Bigr)\log\ell .
\]

\begin{theorem}[Arbitrary face probabilities]\label{thm:speed}
For every sequence $0<p_N<1$ there is cutoff at
\begin{equation}\label{eq:tstar}
t_*=(m+r)\max\Bigl\{LA,\ \frac{c_*\ell}{r}\Bigr\}=\max\Bigl\{\frac{LNm}{(1-p)\log N},\ \frac{c_*\log N}{p}\Bigr\}.
\end{equation}
More precisely, with $z_x=\Phi^{-1}(1-x)$ and $\Phi$ the standard normal distribution function, uniformly in the speed,
\begin{equation}\label{eq:quantile}
\frac{t_x}{m+r}=\max\Bigl\{LA,\ \frac{c_*\ell+z_x\sqrt{c_*\ell}}{r}\Bigr\}+O_x(w).
\end{equation}
The same holds for integer steps with rounding and the appropriate parity target.
\end{theorem}

Theorem~\ref{thm:uniform} is the case $r=1$, since $m+1=n/2$ and $\log N=\log n-\log 2+O(1/n)$. In terms of $\kappa=rN/\ell^2$ the two terms in \eqref{eq:tstar} coincide at $\kappa=c_*/L=0.0432504\ldots$; for smaller $\kappa$ the face term dominates.

\subsection{Conditioning on the faces}
A \emph{face calendar} $\cF$ records all outer arrival times and signed marks. Given $\cF$ the corner action is deterministic. Compare the conditional law of $X_t$ with the uniform measure on the fibre with that corner action; later increments transport this reference, so the conditional distance is nonincreasing in time. Let $\tau_x(\cF)$ be its first passage to $[0,x]$, in class units, and let $U_j$ be the arrival time of the $j$-th face in face units (so $U_j/r$ is a class time).

\begin{theorem}[Conditional concentration and profile]\label{thm:conditional}
With $J=\lceil c_*\ell\rceil$, $\tau_x(\cF)=\max\{LA,U_J/r\}+O_\Pr(w)$. Put $b_N=(L\kappa-c_*)\sqrt{\ell}/c_*$ and $t(z)=(c_*\ell+z\sqrt{c_*\ell})/p$. If $b_N\to-\infty$ then $d(t(z))\to1-\Phi(z)$ for every fixed $z$. If $b_N\to b\in\mathbb R$ the limit is $1$ for $z<b$ and $1-\Phi(z)$ for $z>b$.
\end{theorem}

When faces dominate, the ordinary window, of physical size $\sqrt{c_*\ell}/p$, is created by the random time of the decisive face; given a typical calendar the transition is narrower.

\subsection{Forbidding the middle slices}
For odd $n$ one may delete the three middle layers from the generating set. Then a different, slower mechanism controls the face term.

\begin{theorem}[No middle turns]\label{thm:nomiddle}
For the odd cube without middle moves and every sequence $0<p_N<1$, $t_x\sim (N+r)\max\{LA,c_0\ell/r\}$ for each fixed $x$, where $c_0=1/(2\lambda_0)$ and $\lambda_0$ is the almost sure decay exponent of \S\ref{sec:nomiddle}. Moreover $c_0\ge 3/(2\log(8/5))=3.19146\ldots>c_*=2.33948\ldots$.
\end{theorem}

\subsection{Context}
Demaine, Demaine, Eisenstat, Lubiw and Winslow \cite{DDELW} showed that the diameter of the $n\times n\times n$ cube group is of order $n^2/\log n$. The counting argument behind the diameter lower bound is also the lower bound here; the content of Theorem~\ref{thm:uniform} is that a random word achieves the counting bound in total variation, with the sharp constant. The configuration groups of large cubes are described in \cite{BLP,Salkinder}; we derive the particular fibres we need directly from permutation generators so that labelling conventions are explicit. Random scrambling of the fixed $3\times3\times3$ cube is studied in \cite{QRY}. We use the notation of \cite{LP} and standard symmetric-group character theory \cite{Sagan}. No diameter upper bound is used.

\subsection{Strategy}\label{subsec:strategy}
A centre sticker whose absolute coordinates are $\{i,j,B\}$, with $i\ne j$ inner magnitudes and $B=N+1$ the boundary, lies in one of two $24$-point orbits, and in suitable labels inner moves act identically on the two. A pair of such orbits therefore carries two permutations $(x,y)$ with two different kinds of information: the \emph{relative} permutation $xy^{-1}$, unchanged by inner moves acting on both orbits, and the \emph{linked} coordinate $y$. Each carries $L$ nats at equilibrium once signs are fixed, and there are about $N^2/2$ pairs, which is the source of $LN^2=\tfrac14Ln^2$.

\emph{Entropy of a row (\S\ref{sec:row}).} Fix a depth $i$; its row consists of its own pieces and the $N-1$ pairs incident to it. Removing a row lowers the equilibrium entropy by $2L(N-1)+O(1)$. If many of the twelve letters at depth $i$ keep substantial posterior mass, a short independent future experiment forces entropy along the linked translations of the whole row (\S\ref{subsec:short}); if few do, the entropy deficit decreases quickly by an entropy production bound. The arrival times of the turns at depth $i$ supply the relative half: their positions in continuous time carry about $\log N$ nats each, and there are about $T$ of them by class time $T$ (\S\ref{sec:timing}). Adding the two contributions with the chain rule shows each depth costs $L/\ell$ units of class time, which integrates to $LA$.

\emph{From entropy to total variation (\S\ref{sec:smoothing}).} At time $LA$ the remaining entropy is $O(N^2/\ell^{10})$, small compared with $N^2$ but still divergent, so Pinsker's inequality does not suffice. We remove a small amount of mass from the path measure so that the remaining measure has nearly uniform projections onto \emph{every} sparse graph of pairs simultaneously, and then use matchings of disjoint commutators to kill dense supports.

\emph{Slow faces (\S\ref{sec:slow}).} When faces are rare the relative permutation of each pair receives, at each face, an independent uniform conjugate of a permutation of cycle type $(4,4,1^{16})$, whose standard character ratio is $15/23$. Summing over order $N^2$ pairs gives the threshold $c_*\ell$ faces. This requires the pieces of a single depth (wings and diagonal centres) to mix strictly faster, which is a finite spectral problem solved in \S\ref{sec:spectral}.

\subsection*{Acknowledgement of the source} The architecture of the proof---the row inequality, the timing estimate, the simultaneous truncation, the slow-face analysis and the extension to odd cubes---is due to ChatGPT's draft \cite{GPT}. This version reorganizes it, expands several compressed steps into stated lemmas (Lemmas~\ref{lem:jointgood}, \ref{lem:occupation}, \ref{lem:collision}, \ref{lem:suffix}, \ref{lem:own}, and the commutation remark before \eqref{eq:matching}), and replaces one compactness argument with an explicit bound (Lemma~\ref{lem:explicit}).

\section{The configuration group and the row deficit}\label{sec:group}

Until \S\ref{sec:odd} the side is even, $n=2N+2$, so $m=N$. Locally inside the row argument the letter $m$ also denotes the number of depths retained in a subcube; this is consistent since the subcube on $m$ depths is the even cube of side $2m+2$.

\subsection{Orbits}
Use signed coordinates with magnitudes $1,\dots,N,B$, where $B=N+1$ is the boundary. A sticker is a cubie position together with an outward normal. A \emph{depth} is a nonzero inner magnitude; it comprises two parallel slices for each of three axes. A \emph{depth letter} at $i$ specifies an axis, a signed level of magnitude $i$ and a direction; there are twelve, each of rate $\frac1{12}$ in class time. Products are in chronological order and act on the right.

A centre has one boundary coordinate, a wing two, a corner three. The \emph{diagonal centres} and \emph{wings} at depth $i$ have absolute coordinate multisets $\{i,i,B\}$ and $\{i,B,B\}$; their two permutations are the \emph{own data} of depth $i$. For distinct depths $i,j$ the multiset $\{i,j,B\}$ gives $48$ positions; signed permutation matrices of determinant one act freely on triples of distinct nonzero coordinates, so these split into two orbits of $24$, the \emph{pair} (or \emph{edge}) $e=\{i,j\}$. Reflecting the boundary coordinate identifies the two orbits so that every inner move acts by the same permutation on both. Put
\[
J=A_{24}\times A_{24},\qquad \Delta=\{(v,v):v\in A_{24}\},\qquad \Gamma=\{(x,y)\in S_{24}^2:\sgn x=\sgn y\}.
\]

\begin{lemma}[Finite structure]\label{lem:finite}
The following hold, independently of $N$; all are verified by exact permutation-group computations (\S\ref{sec:finite}).
\begin{enumerate}[label=\textup{(\roman*)}]
\item There are $144$ commutators $[u,v]$ of a depth-$i$ letter $u$ with a depth-$j$ letter $v$; $96$ of them are nontrivial and each is a pair of $3$-cycles, one in each orbit of $e=\{i,j\}$. They fix every other coordinate and generate $\Delta_e$, of order $a$.
\item For every face $f$, $\langle\Delta_e,f^{-1}\Delta_e f\rangle=J_e$, of order $a^2$. Each $J_e$ is normal in the whole group and supported on $e$.
\item The own inner group (diagonal centres, wings) at a depth has order $2^{22}\,12!$; adjoining its conjugates along a prescribed two-face tour gives $A_{24}\times S_{24}$. The corner group has order $3^7\,8!$.
\item If $s_0$ is the corner sign and $s_i$ the wing sign at depth $i$, the diagonal-centre sign at $i$ is $s_0$ and both orbit signs of the pair $\{i,j\}$ equal $s_0s_is_j$.
\end{enumerate}
\end{lemma}

\begin{lemma}[Generating alphabets on a pair]\label{lem:finite2}
Let $\mathcal A$ be the twelve letters of a parent depth acting on a pair, $b$ a leaf letter and $f$ a face as specified in \S\ref{sec:finite}. Then $\langle\mathcal A,\,b^{-1}\mathcal Ab,\,b^{-1}f^{-1}\mathcal Afb\rangle=\Gamma$, of order $2a^2$, and $\langle\mathcal A,\,b^{-1}\mathcal Ab:\ b\text{ a leaf letter}\rangle$ is the linked $S_{24}$, of order $2a$.
\end{lemma}

Consequently the normal closure $H$ of the inner moves is exactly the kernel of the corner action, and modulo $\prod_eJ_e$ the own factors are independent. For the inner moves alone the corresponding kernel on own data is $\prod_e\Delta_e$. All assertions reduce to boundedly many templates because a turn depends only on equalities of magnitudes and on signs. Hence
\[
\log|G_n|=LN^2+O(N).
\]

\subsection{Conditional entropy of a row}
A pair $\{i,j\}$ seen from a fixed target $i$ is a \emph{spoke}. In calculations that reveal other depth histories the target is the \emph{leaf} and the other depths are \emph{parents}.

Fix the face calendar $\cF$ through an observation time and keep the endpoint in the original coordinate frame; the reference measure is Haar measure on the corresponding coset of $H$. For the subcube on $m$ depths (same class time and face rate), its marginal is exactly the smaller model. Write
\[
D_m(T)=\E_{\cF}\,\Dkl(q_{m,T,\cF}\,\|\,\pi_{m,\cF}),\qquad D_0=0,\qquad I_m=D_m-D_{m-1}.
\]
For a specified depth let $X$ be its own data with its $m-1$ incident pairs and $\cO$ all remaining coordinates, and let $q=\mathcal L(X\mid\cO,\cF)$. With $Q=|A_{24}\times S_{24}|$,
\begin{equation}\label{eq:Im}
I_m(T)=\log Q+2L(m-1)-H(X\mid\cO,\cF),\qquad 0\le I_m\le Cm.
\end{equation}
Indeed, given $\cO$ (which contains $s_0$ and the $s_j$, $j\neq i$) the reference fibre of $X$ consists of a diagonal permutation in a coset of $A_{24}$, a wing permutation in $S_{24}$, and for each spoke a coset of $J$ fixed by Lemma~\ref{lem:finite}(iv); its size is $Q\,a^{2(m-1)}$, and \eqref{eq:Im} is the chain rule for relative entropy.

\begin{lemma}[Transport]\label{lem:transport}
Condition on the past and future face paths, let $W$ be an independent future word of duration $s$, let $p_W$ be the old posterior transported by $W$ and $g$ the new posterior. Then
\begin{equation}\label{eq:transport}
\E\,\Dkl(p_W\|g)=I_m(T)-I_m(T+s).
\end{equation}
In particular $I_m$ is nonincreasing, and on every interval of length $h$ the time average of \eqref{eq:transport} is at most $Cms/h$.
\end{lemma}

\begin{proof}
Right multiplication acts coordinatewise on orbits, so the new background $\cO'$ is the old background times the restriction of $W$, and $(\cO',W)$ determines $\cO$. Hence $H(X'\mid\cO',W,\cF)=H(X\mid\cO,\cF)$, and $H(X'\mid\cO',\cF)-H(X'\mid\cO',W,\cF)=I(X';W\mid\cO',\cF)=\E\Dkl(p_W\|g)$. Rearranging with \eqref{eq:Im} gives \eqref{eq:transport}. Averaging $I_m(T)-I_m(T+s)$ over $T$ in an interval of length $h$ telescopes to at most $(s/h)\max I_m\le Cms/h$.
\end{proof}

\subsection{Entropy production}
Fix $0<\lambda<e^{-1}$. For a row letter $b$ put $r_b(X)=q(Xb)/q(X)$; since $b$ fixes $\cO$ this is also the ratio of full-state masses. Call $b$ \emph{good} if $r_b\ge\lambda$ and let $\beta$ be the fraction of bad letters at the specified depth.

\begin{lemma}[Entropy production]\label{lem:production}
At deterministic positive times, almost everywhere,
\begin{equation}\label{eq:production}
-D_m'(T)\ \ge\ m\bigl(\log(1/\lambda)-1\bigr)\,\E\beta(T).
\end{equation}
\end{lemma}

\begin{proof}
Face jumps translate the law and the reference together and do not change relative entropy. For the inner generator, inverse symmetry of the letter set gives
\[
-\frac{d}{dT}\Dkl(q\|\pi)=\sum_b\rho_b\,\E_q\bigl[-\log r_b+r_b-1\bigr],
\]
using $\E_q r_b=1$; here $\rho_b=\frac1{12}$ for each of the $12m$ depth letters. Each summand is nonnegative and, since $t\mapsto -\log t+t-1$ decreases on $(0,1)$, a bad letter contributes at least $\log(1/\lambda)+\lambda-1\ge\log(1/\lambda)-1$. All depths have the same mean by symmetry. The support is invariant under current inner letters after any positive face-free interval, which justifies the derivative (regularize by compatible Haar measure, integrate between jumps and pass to the limit).
\end{proof}

\section{The row inequality}\label{sec:row}

\subsection{A product estimate for small sets}
For a subgroup $K$ write $P_K$ for uniform right averaging over $K$. We use counting measure except where uniform probability on an orbit is specified.

\begin{lemma}[Product estimate]\label{lem:product}
Let $U=\bigotimes_jU_j$ be a tensor product of averages of right translations, with one further deterministic translation allowed on an own factor. Suppose that for some $c>0$ and $0<z\le1$,
\begin{equation}\label{eq:Ugap}
I-U_jU_j^*\ \ge\ cz\,(I-P_{K_j})
\end{equation}
for each $j$, where $K_j$ acts by right translation on spoke $j$ and ranges over a fixed finite list. Put $K=\prod_jK_j$. For a probability $q$, $f=\sqrt q$ and $E_d=\{q>e^dP_Kq\}$,
\begin{equation}\label{eq:product}
\langle \one_{E_d}f,\,Uf\rangle\ \le\ e^{-c'zd},
\end{equation}
where one may take $c'=c_1/4$ with $c_1=\min\{\tfrac12,\,c/(2+L)\}$.
\end{lemma}

\begin{proof}
By Cauchy--Schwarz the square of the left side is at most $\langle \one_{E_d}f,UU^*\one_{E_d}f\rangle$. Positive semidefinite order is preserved under tensor products of positive operators, so $UU^*\le\bigotimes_j\exp[-cz(I-P_{K_j})]$.

On a uniform orbit of size $b\le a$, the square root of the one-coordinate operator $\exp[-cz(I-P)]$ contracts $L^p$ to $L^2$ for $p=2-u$, $u=c_1z$. Indeed, for $1<p\le2$,
\[
\|h\|_p^2\ \ge\ (\E h)^2+(p-1)\|h-\E h\|_p^2\ \ge\ (\E h)^2+(p-1)\,b^{1-2/p}\operatorname{Var}h .
\]
The first inequality follows by differentiating $t\mapsto\|\E h+t(h-\E h)\|_p^2$ twice: the term from the outer power $2/p$ is nonnegative, and H\"older gives $(\E|v|^p)^{(2-p)/p}\E|v|^{p-2}w^2\ge\|w\|_p^2$ for $v=\E h+tw$, $w=h-\E h$; one integrates on the intervals between zeros of $v$, using continuity of the first derivative. The second is comparison of norms on $b$ points. Now $-\log\bigl((p-1)b^{1-2/p}\bigr)=-\log(1-u)+\frac{u}{2-u}\log b\le u(2+L)\le cz$ for $u\le\frac12$, so the variance coefficient is at least $e^{-cz}$, which is what the contraction requires. Mixed-norm Minkowski tensorizes the contraction.

Inside each product orbit of $K$ the uniform fraction of $E_d$ is at most $e^{-d}$ by Markov's inequality. Restricting to this set costs a factor $e^{-d(2/p-1)}\le e^{-du/2}$ in squared norm by H\"older, since $2/p-1=u/(2-u)\ge u/2$. Summing over orbits and restoring the counting weights gives \eqref{eq:product}. No preservation of orbits by $U$ is needed.
\end{proof}

\subsection{The short experiment}\label{subsec:short}
Fix a target letter $b$ at depth $i$. For each spoke $j$ let $K_{bj}$ be generated by the commutators $vbv^{-1}b^{-1}$ on that pair, for all twelve letters $v$ at $j$, and $K_b=\prod_jK_{bj}$. All these lie in the linked diagonals.

Over a future interval of length $s=o(1)$ expose the face word $\Ff$ including its times, and write the increment as $\Ff H$ with all faces moved to the left; inner turns in $H$ are then conjugated by the remaining suffix of faces. Write $q^{\Ff}$ for the old row law transported by $\Ff$. Discard the event that the target depth rings, of probability at most $s$. On the remaining event the other depth paths are independent and only parent $j$ affects spoke $j$ in $H$; the own action is trivial.

Suppose the suffix face frame equals the identity on the finite templates for a time at least $\theta s$. Then in each parent factor the empty word has probability at least $e^{-s}$ and each original letter $v$ has probability at least $e^{-s}\theta s/12$ (one ring at such a time). The operator $U=\E\,R_{HbH^{-1}}$, $R_gf(x)=f(xg)$, then satisfies \eqref{eq:Ugap} with $z=\theta s$: in the Dirichlet form of $I-U_jU_j^*$ keep only the empty and one-letter alternatives in the two factors, whose differences are the generating commutators and their inverses, and use the spectral gap of each fixed finite subgroup orbit; all other alternatives contribute nonnegative forms. One may use the ambient permutation products, extending the row density by zero, since the commutators preserve legal fibres.

The occupation assumption fails with probability at most $C/B'+B'\theta$ for every $B'\ge1$ and all small $\theta$, uniformly in $r$: if $rs\le B'$ use the absence of a face in the last $\theta s$; otherwise reverse the suffix process and use occupation concentration for the finite face walk at time $rs$, as in Lemma~\ref{lem:occupation}. For $r\le1$ it suffices to discard all faces in the short interval, at cost $s$.

\begin{lemma}[Good letters test the row]\label{lem:jointgood}
Let $X^{\Ff}$ denote the old row (at time $T$) transported by $\Ff$, and let $b$ be good \emph{at time $T+s$} for the actual endpoint. Then, in mean over $T$ in any interval of length $h$,
\begin{equation}\label{eq:jointgood}
\Pr\Bigl\{b\ \text{good at }T+s,\ \ q^{\Ff}(X^{\Ff})>e^d(P_{K_b}q^{\Ff})(X^{\Ff})\Bigr\}\ \le\ e(s,\theta,d),
\end{equation}
where $e(s,\theta,d)=s+\Pr(\text{occupation fails})+Cms/(\lambda h)+2\lambda^{-1/2}e^{-c\theta sd}$. This is a bound on a \emph{joint} probability; the future product operator is never conditioned on the good-letter event.
\end{lemma}

\begin{proof}
\emph{Posterior comparison.} Condition on the initial background, faces and the realized increment; then the final row $y$ has law $p_W$ from Lemma~\ref{lem:transport}. If $g(yb)\ge\lambda g(y)$ but $p_W(yb)<\frac\lambda4p_W(y)$, then either $\sqrt{g(y)}<\frac34\sqrt{p_W(y)}$, so $y$ contributes at least $p_W(y)/16$ to $\sum(\sqrt{p_W}-\sqrt g)^2$, or $g(yb)\ge\frac9{16}\lambda p_W(y)$ and $yb$ contributes at least $\lambda p_W(y)/16$. Since $y\mapsto yb$ is injective and $\sum(\sqrt p-\sqrt g)^2\le\Dkl(p\|g)$, the $p_W$-mass of such $y$ is at most $32\lambda^{-1}\Dkl(p_W\|g)$, whose time mean is at most $Cms/(\lambda h)$ by Lemma~\ref{lem:transport}.

\emph{The ratio event.} Now retain only the old background, past calendar and future face path, and average over the inner increment afresh. On the no-target-ring event $y=xH$ where $x$ has law $q^{\Ff}$ \emph{independently} of $H$, and $p_W(yb)/p_W(y)=q^{\Ff}(xHbH^{-1})/q^{\Ff}(x)$. On $\{q^{\Ff}(xg)\ge\frac\lambda4q^{\Ff}(x)\}$ we have $q^{\Ff}(x)\le 2\lambda^{-1/2}\sqrt{q^{\Ff}(x)q^{\Ff}(xg)}$. Hence the probability that the ratio event holds and $x\in E_d$ is at most
\[
2\lambda^{-1/2}\sum_x\one_{E_d}(x)\sqrt{q^{\Ff}(x)}\;\E_H\sqrt{q^{\Ff}(xHbH^{-1})}=2\lambda^{-1/2}\langle\one_{E_d}f,Uf\rangle\le2\lambda^{-1/2}e^{-c\theta sd}
\]
by Lemma~\ref{lem:product}. Adding the target-ring and occupation failures proves \eqref{eq:jointgood}.
\end{proof}

\subsection{Combining good letters}
Let $B$ be the random set of good target letters at time $T+s$ and put $K_{B,j}=\langle K_{bj}:b\in B\rangle$, $K_B=\prod_jK_{B,j}$; from now on rows are transported by $\Ff$.

\begin{lemma}[Subgroup sizes]\label{lem:index}
Over subsets of $12-i$ letters, the exact minimum of $|K_{B,j}|$ is $a/I_i$, with
\[
\begin{array}{c|ccccc}
i&0\text{--}5&6,7&8,9&10,11&12\\\hline
I_i&1&552&29654190720&1295295050649600&a
\end{array}
\]
The integer inequalities $I_i^{12}\le a^i$ hold, so $\log|K_{B,j}|\ge(1-\beta)L$ with $\beta=1-|B|/12$.
\end{lemma}
This is a finite check over the $2^{12}$ subsets in each role (\S\ref{sec:finite}).

For a subgroup $K$ put $\Psi_K(p)=\Dkl(p\|P_Kp)$.

\begin{lemma}[Combining letters]\label{lem:combine}
For each fixed $B$, $\Psi_{K_B}(p)\le C\sum_{b\in B}\Psi_{K_b}(p)$, with $C$ independent of the number of spokes.
\end{lemma}

\begin{proof}
On one orbit of one coordinate: for $h$ in a generating subgroup, $\|\sqrt p-R_h\sqrt p\|_2^2\le4\Psi_{K_b}(p)$ through the invariant average; telescope over words of bounded length in the fixed generated group, average over that group, and use the finite inequality $\Dkl(v\|u_n)\le2(\log n+2)\bigl[1-(\sum\sqrt{v})^2/n\bigr]$ on an orbit of size $n$, which follows from $2x^2\log x-x^2+1\le(\log n+2)(x-1)^2$ on $[0,\sqrt n]$.

For many coordinates, condition on the product orbit of $K_B$ and expand entropy coordinate by coordinate. If $X$ is the input and $Y$ its coordinatewise smoothing by the $K_{bj}$, then $Y_j$ and $Y_{<j}$ are conditionally independent given $X_{<j}$, so $H(Y_j\mid Y_{<j})-H(X_j\mid X_{<j})\ge H(Y_j\mid X_{<j})-H(X_j\mid X_{<j})$. Summing over $j$ shows the joint entropy gain is at least the sum of one-coordinate gains, which gives the claim on each orbit and hence globally.
\end{proof}

\begin{lemma}[The adaptive label]\label{lem:adaptive}
Given the initial background, old calendar and future faces, let $q'_B$ be the law of $X^{\Ff}$ after also revealing $B$. Then
\begin{equation}\label{eq:adaptive}
\E\,\Psi_{K_B}(q'_B)\le C(1+d+m\,e),
\end{equation}
in time mean over intervals of length $h$, with $e$ the right side of \eqref{eq:jointgood}.
\end{lemma}

\begin{proof}
For a fixed subgroup $K$, averaging orbit-constant functions gives
\[
\Psi_K(q'_B)=\E_{q'_B}\log\frac{q^{\Ff}}{P_Kq^{\Ff}}+\Dkl(q'_B\|q^{\Ff})-\Dkl(P_Kq'_B\|P_Kq^{\Ff}),
\]
because $\log(P_Kq^{\Ff}/P_Kq'_B)$ is $K$-invariant. Drop the last term. The middle term has mean $I(X^{\Ff};B)\le H(B)\le12\log2$. For $K=K_b$ the first term is at most $d$ off the set $E_d$ and at most $\log|K_b|\le Lm$ on it, so
\[
\E\Bigl[\one_{\{b\in B\}}\E_{q'_B}\log\frac{q^{\Ff}}{P_{K_b}q^{\Ff}}\Bigr]\le d+Lm\,\Pr(b\in B,\ X^{\Ff}\in E_d)\le d+Lm\,e
\]
by Lemma~\ref{lem:jointgood}. Sum over the twelve letters and apply Lemma~\ref{lem:combine}.
\end{proof}

\subsection{The main inequality}
Take on every spoke the right-action orbit of the whole linked group $\Delta$; on each parity fibre this has an alphabet of size $a$. Let $Z$ be the array of these orbit labels. The timing estimates of \S\ref{sec:timing} give
\begin{equation}\label{eq:timing}
H(Z\mid\cO,\cF,\Ff,\text{target own data})\ \ge\ L(m-1)-\Erow ,
\end{equation}
with $\Erow$ specified there. Multiplying by future faces only conjugates the labelling subgroup.

\begin{proposition}[Row inequality]\label{prop:row}
With $v=L/(\log(1/\lambda)-1)$,
\begin{equation}\label{eq:row}
I_m(T)\le L(m-1)\E\beta(T+s)+\cE_m(T)\le -vD_m'(T+s)+\cE_m(T),
\end{equation}
where $\cE_m\ge0$ has mean on every interval of length $h$ at most $C(1+d+me)$ plus the mean of $\Erow$.
\end{proposition}

\begin{proof}
Write $C_0=(\cO,\cF,\Ff)$ and $R$ for the $K_B$-orbit of $X^{\Ff}$; given $(C_0,B)$, $R$ determines $Z$. Since $\Ff$ is independent and acts bijectively, and since right translation is free on each pair,
\begin{align*}
H(X\mid\cO,\cF)&=H(X^{\Ff}\mid C_0)\ge H(X^{\Ff}\mid C_0,B)=H(R\mid C_0,B)+H(X^{\Ff}\mid R,C_0,B)\\
&\ge H(Z\mid C_0)-12\log2+\E\bigl[\log|K_B|-\Psi_{K_B}(q'_B)\bigr].
\end{align*}
Insert \eqref{eq:timing}, Lemma~\ref{lem:index} and \eqref{eq:adaptive} into \eqref{eq:Im}; the own data contribute $\log Q=O(1)$. This is the first inequality. The second follows from \eqref{eq:production} at time $T+s$, since $L(m-1)/m\le L$.
\end{proof}

\subsection{Accumulating the row inequality}
\begin{proposition}[Entropy bound]\label{prop:entropy}
There are absolute constants $C_0,C_1$ such that $D_N(2h+Nv)\le C_1N^2/\ell^{10}$ for $r\ge1$, with $v=L/(\ell-80\log\ell-1)$, and $D_N(T_a)\le C_1N^2/\ell^{30}$ for $0<r\le1$, where $T_a=LA+C_0(h+1/r)\log\ell$.
\end{proposition}

\begin{proof}
Let $\phi$ be a fixed smooth probability density on $(0,1)$ and $V_m(t)=\int_0^1D_m(t+hu)\phi(u)\,du$. Then $|V_m''|\le CN^2/h^2$ and $D_m(t+h)\le V_m(t)\le D_m(t)$. If the time mean of $\cE_m$ on $[t,t+h]$ is at most $\cE$, Taylor's formula applied to $V_m(t)+vV_m'(t+s)$ and \eqref{eq:row} give
\begin{equation}\label{eq:taylor}
V_m(t+v)\le V_{m-1}(t)+C\bigl\{\cE+(v^2+vs)N^2/h^2\bigr\}.
\end{equation}
Use $t=t_0+(m-1)v$ and sum from $m=1$ to $N$; depth zero has zero deficit.

\emph{Rates $r\ge1$.} Take $h=t_0=N/\ell^2$, $\lambda=\ell^{80}/N$, $s=\ell^{50}/N$, $d=N/\ell^{10}$, $\theta=\ell^{-24}$, $B'=\ell^{12}$. Then $ms/(\lambda h)\le\ell^{-28}$, the occupation loss is $O(\ell^{-12})$, $\theta sd=\ell^{16}$ so the last term of $e$ is negligible, and \S\ref{sec:timing} gives $\Erow=O(1)$ on the relevant intervals. Summing, the error is $N\cdot O(d+mN\ell^{-12}+1)+N\cdot O(\ell^2)=O(N^2/\ell^{10})$, and $D_N(2h+Nv)\le V_N(h+Nv)$.

\emph{Rates $0<r\le1$.} For large absolute $B_0,D_0$ put $b_0=\lceil h+B_0/r\rceil$, $t_0=D_0b_0\log\ell$, $\lambda=\ell^{120}/N$, $s=\ell^{50}/N$, $d=N/\ell^{32}$, $\theta=1$ (exclude faces in the short experiment at cost $s$). Then $ms/(\lambda h)\le\ell^{-68}$ and $sd=\ell^{18}$. On the intervals $t_0+(m-1)v\le T\le t_0+(m-1)v+h$ with $v=L/(\ell-120\log\ell-1)$, Proposition~\ref{prop:slowtiming} gives \eqref{eq:timing} with $\Erow=O(1+N/\ell^{40})$, so the mean error in \eqref{eq:row} is $O(1+N/\ell^{32})$. Since $Nv-LA=O(h\log\ell)$, $t_0=O((h+1/r)\log\ell)$ and $N\ell^2=o(N^2/\ell^{30})$, the claim follows with monotonicity.
\end{proof}

At any later time chosen by the calendar the pathwise deficit can only decrease, since conditional increments transport compatible Haar measure.

\section{Entropy in the arrival times}\label{sec:timing}

Call one depth the leaf and the others parents. Parent histories are exposed only inside the proof of the lower bound \eqref{eq:timing}, where extra conditioning is harmless. Given the faces and a \emph{leaf record}, each parent is still driven by its own independent clock. For two \emph{completions} of the leaf (two draws of the hidden leaf times given the record) we use the same history of each parent in both copies. The record fixes the leaf own data and boundary actions, including parity.

\subsection{Protected times for rates at least one}
Take $B_1=\lceil\ell^4\rceil$ future units and cells of width $d_1=1/\lceil\ell^4\rceil$. The record exposes, in every cell, the number and ordered marks of leaf arrivals, and all times in cells with at least two leaf arrivals (this fixes the interleaving with faces there). In a cell with a single leaf arrival it exposes the value of the face prefix from the cell start to the arrival, as an element of the finite joint action on the own data and both pair templates; let $E$ be the set of times in the cell with this prefix value.

\begin{lemma}[Occupation test]\label{lem:occupation}
Call a block of $B_1$ consecutive units \emph{balanced} if, after deleting the cells containing leaf arrivals, every leaf-and-face state of the finite background walk is occupied for at least half its stationary fraction of the remaining time. Then:
\begin{enumerate}[label=\textup{(\alph*)}]
\item the event is measurable with respect to the record, and invariant under translation of the incoming state;
\item it fails with probability $O(B_1^{-1})$, uniformly in $r\ge1$;
\item the deleted duration is at most $4B_1d_1$ except on an event of probability $e^{-cB_1}$.
\end{enumerate}
\end{lemma}

\begin{proof}
(a) Outside cells with leaf arrivals the boundary words are known from the record, so occupation of each state is a function of the record; translating the incoming state permutes the states and preserves the stationary fractions. (b) The finite background walk has a symmetric generator whose gap is at least its rate-one gap (faces only add positive generators). Under stationarity the variance of the occupation time of each state over $B_1$ units is $O(B_1)$, by integrating the exponentially decaying covariance; starting from the identity changes probabilities by at most a factor of the group size. Chebyshev's inequality and a union over the finitely many states give failure $O(B_1^{-1})$. (c) The number of leaf arrivals in $B_1$ units is Poisson with mean $B_1$; each deletes at most two cells.
\end{proof}

Given the record, the time in a singleton cell is uniform on $E$, so its elapsed occupation coordinate is uniform on $[0,|E|]$, even when $E$ is disconnected. Discard cells with $|E|<d_1/\ell^2$; by summing over the finitely many prefix values this costs $O(\ell^{-2})$ per candidate. Cap the leaf count of each unit at $\lceil\ell^2\rceil$, discarding overfull units, and require the following $B_1$ units to be balanced. The expected retained count per interior unit is $1-O(\ell^{-2})$. Colouring units by residue modulo $B_1+1$ and applying a bounded-difference inequality in each colour, for $T\in[N/\ell^2,CA]$ there are, except with probability $\exp(-N/\ell^{C})$,
\begin{equation}\label{eq:Uyield}
U\ge(1-1/\ell)T
\end{equation}
retained independent uniform coordinates, each of width at least $c\ell^{-6}$. Unused times are exposed. The selection never inspects the hidden occupation coordinates.

\subsection{The collision estimate}
Write $D$ for the sum of the $U$ absolute differences between the occupation coordinates of two completions. For one parent, the joint evolution of the two copies of a pair, in the moving frame of the two leaf-and-face paths, is a time-ordered product of symmetric parent heats $e^{-tA(\cdot)}$ acting on functions of $(x_1,x_2)\in\Gamma^2$.

\begin{lemma}[Collision operator]\label{lem:collision}
Let $\mathcal K=\ker P_{J\times\{1\}}$, the functions killed by averaging the first copy over $J$. Then $\mathcal K$ is invariant under all the parent generators, and on $\mathcal K$ the time-ordered product has operator norm at most $\exp(-cD/\ell^{14})$.
\end{lemma}

\begin{proof}
\emph{Invariance.} Every generator is a right translation by an element of $S_{24}^2\times S_{24}^2$, and $J\times\{1\}$ is normal there, so $P_{J\times\{1\}}$ commutes with every generator.

\emph{Mismatch.} Between the two times in a selected cell, visits to $E$ create a mismatch of duration $\Delta'$, the difference of the occupation coordinates. A parent letter $v$ at accumulated background $g$ acts as $gvg^{-1}$; during a mismatch the two copies have backgrounds $g$ and $gb$ (in one order or the other), $b$ the leaf mark. Comparing the mismatched generator with the matched one gives, in one copy, $g\,v^{-1}bvb^{-1}g^{-1}$, a conjugate of a cross-depth commutator, which for suitable $v$ is a pair of $3$-cycles by Lemma~\ref{lem:finite}(i). The balanced condition guarantees that the common frames $1,b_*^{-1},b_*^{-1}f_*^{-1}$ of the three-alphabet test of Lemma~\ref{lem:finite2} are each occupied for a fixed fraction of the block; their parent conjugates generate the common diagonal $\Gamma$. The normal closure under $\Gamma$ of a pair of nontrivial $3$-cycles in one copy is $J\times\{1\}$: commuting with an even element in a single factor produces a nontrivial element of $A_{24}\times1$, and simplicity of $A_{24}$ does the rest. Therefore the integrated generator over the protected block dominates $c\Delta'(I-P_{J\times\{1\}})$, the constant being a minimum over finitely many templates.

\emph{Energy.} For $v'=-A(t)v$ with $0\le A(t)\le CI$ on an interval of length $b$, put $E_0=\int\langle v,A(t)v\rangle dt$. The squared norm decreases by $2E_0$, and $\sup_t\|v(t)-v(0)\|^2\le CbE_0$ by Cauchy--Schwarz, so $\int\langle v(0),A(t)v(0)\rangle dt\le C(1+b^2)E_0$. With $b=B_1=\ell^4$ each protected piece loses squared norm at least $c\Delta'/\ell^8$. Colouring by unit residue and candidate number within a unit gives $O(\ell^6)$ families of disjoint intervals; choose the family with the largest sum of differences, at least $D/O(\ell^6)$. All other pieces are contractions, and the pieces of the chosen family act on $\mathcal K$ by invariance. Hence the norm is at most $\exp(-cD/\ell^{14})$, without ever commuting different heats.
\end{proof}

Fix a successful leaf record and the faces, and average over independent parent histories. For a balanced label of alphabet $a$ on each legal parity fibre, the normalized equality test $a\one_{\{Z(y_1)=Z(y_2)\}}-1$ on equal-sign fibres (zero on unequal signs) is killed by first-copy $J$-averaging, as is $a^2\one_{\{y_1=y_2\}}-1$ for full pair outputs. By Lemma~\ref{lem:collision} and finite norm comparison, the normalized probability of equality on one spoke, averaged over the parent, is at most $\min\{a,1+Ce^{-cD/\ell^{14}}\}$.

\begin{proposition}[Timing for $r\ge1$]\label{prop:fasttiming}
On the integration intervals of Proposition~\ref{prop:entropy}, \eqref{eq:timing} holds with $\Erow=O(1)$.
\end{proposition}

\begin{proof}
Multiplying the one-spoke bounds over the $m-1$ conditionally independent parents and averaging over two completions bounds $\E\sum_zP(Z=z)^2$, the mean collision probability, times $a^{m-1}$. If $D>\ell^{18}$ the product is $(1+Ce^{-c\ell^4})^{N}=1+o(1)$. Otherwise, since each difference of two independent uniforms on an interval of width at least $c\ell^{-6}$ has density at most $C\ell^6$, the simplex volume gives $\Pr(D\le\ell^{18})\le(C\ell^{24}/U)^U$. On the integration intervals, $T\ge N/\ell^2+(m-1)L/(\ell-80\log\ell-1)$ and $\log U\ge\ell-2\log\ell-O(1)$, so by \eqref{eq:Uyield}
\[
U\bigl(\log U-24\log\ell-O(1)\bigr)\ge L(m-1)+c_2N/\ell,
\]
and $a^{m-1}$ times the probability is negligible. Use $\Dkl\le\log(1+\chi^2)$ and Jensen over good records; failed records cost $O(N)$ times their probability.
\end{proof}

\subsection{Fixed slack}\label{subsec:fixedslack}
For any fixed yield $1-\zeta$, the same construction with large fixed horizons and count caps and a small fixed cell width gives $U\ge(1-\zeta)u$ except with probability $Ce^{-cu}$ on an interval of length $u$, and replaces Lemma~\ref{lem:collision} by $e^{-cD}$. For a nonempty set of $j$ parents, the \emph{centred density component} is obtained by subtracting, in each selected coordinate, the uniform average from the marginal density (the product of the commuting complementary projections); its squared norm is the expectation of the product of centred tests on two completions, hence, for full pair outputs,
\begin{equation}\label{eq:centred}
\E\|\text{centred component on $j$ parents}\|^2\le C^j\min\{e^{-cu},(C/j)^U\},
\end{equation}
using independent bounded-width uniform differences and $\E e^{-t|X-X'|}\le\min(1,C/t)$.

\subsection{Slow faces: a common suffix}
This subsection treats $0<r\le1$; it also supplies estimates for face-free intervals. Here $x,y$ denote full outputs on a pair. The relative difference $x^{-1}y$ of two copies with the same parent path evolves in $\Gamma$; common jumps act on it by conjugation, while a displaced leaf jump acts by one-sided multiplication. Write $U_g$ for conjugation by $g$ on test functions, $C(t)$ for the parent conjugation heat, and $\Pcl$ for averaging over $\Gamma$-conjugacy classes. All operators below preserve the orthogonal complement of the two-dimensional space of functions of the common sign, and we work there.

On a protected suffix consisting of a prescribed face $f$ followed by a leaf mark $b$ and no other background marks, the backward operator is
\[
\mathsf E=C(t_0)\,U_f\,C(t_1)\,U_b\,C(t_2),\qquad t_i\ge g_0>0.
\]

\begin{lemma}[Explicit suffix contraction]\label{lem:explicit}
Let $\gamma_*>0$ be the smallest positive eigenvalue of the three conjugated parent generators and $\delta>0$ the smallest eigenvalue of $\sum_{i}(I-P_i)$ off class functions, where $P_i$ projects onto the kernel of the $i$-th generator. With $\alpha=1-e^{-2g_0\gamma_*}$,
\[
\|\mathsf E\|_{\text{off class functions}}^2\le\rho_0^2:=1-\frac{\delta}{3(\alpha^{-1/2}+2)^2}<1 .
\]
\end{lemma}

\begin{proof}
Moving the unitaries $U_f,U_b$ to one side, $\|\mathsf E\|$ equals the norm of a product $Q_0Q_1Q_2$ of positive contractions $Q_i=e^{-t_iA_i}$, where $A_i$ are conjugates of the parent generator by $1$, $b$, $fb$ (the three alphabets $\mathcal A$, $b^{-1}\mathcal Ab$, $b^{-1}f^{-1}\mathcal Afb$). These generate $\Gamma$ (Lemma~\ref{lem:finite2}), so the common kernel is exactly the class functions and $\delta>0$. Spectrally, $\|v\|^2-\|Q_iv\|^2\ge\alpha\|(I-P_i)v\|^2$. For a unit vector $v$ off class functions let $v_1=Q_2v$, $v_2=Q_1v_1$, $v_3=Q_0v_2$ and $\eps=1-\|v_3\|^2$; each individual loss is at most $\eps$. For a positive contraction, $\|(I-Q)w\|^2\le\|w\|^2-\|Qw\|^2$ since $(1-q)^2\le1-q^2$ on $[0,1]$. Hence $\|(I-P_i)v\|\le(\alpha^{-1/2}+2)\sqrt\eps$ for each $i$, and $\delta\le\sum_i\|(I-P_i)v\|^2\le3(\alpha^{-1/2}+2)^2\eps$.
\end{proof}

During a time discrepancy of length $d'\le d_{\mathrm{slow}}$ between the two versions of a leaf mark, condition on at least one parent jump; the averaged conjugation operator $\widehat C(d')$ then has a single-parent-mark component of weight bounded below. Let $P_2$ be the second one-sided leaf action.

\begin{lemma}[Translated class functions]\label{lem:translated}
$\sup_{0\le d'\le d_{\mathrm{slow}}}\|\widehat C(d')P_2\Pcl\|<1$ on the sign complement.
\end{lemma}

\begin{proof}
The map $d'\mapsto\widehat C(d')P_2\Pcl$ is continuous on a compact interval in a fixed finite dimension, so it suffices to rule out norm one at each $d'$. Equality forces all parent conjugations of the translated class function $R_b\varphi$ to coincide; a commuting parent fixes it, so every parent fixes it. With $U_v\varphi(x)=\varphi(v^{-1}xv)$, a class function satisfies $U_vR_b\varphi=R_{vbv^{-1}}\varphi$; comparing with $R_b\varphi$ gives invariance under right translation by $b^{-1}vbv^{-1}$ and its conjugates, and the other one-sided action follows by inversion. These generate $J$ (Lemma~\ref{lem:finite}), forcing dependence only on the sign. The argument covers both timing orders and $d'=0$ by continuity.
\end{proof}

\begin{lemma}[Block contraction]\label{lem:suffix}
Consider a block containing selected face-free singleton leaf cells followed by a protected suffix, and let $D_j$ be the sum of the absolute timing differences in the block. On the sign complement the block operator has norm at most
\begin{equation}\label{eq:block}
1-\beta_0\bigl(1-e^{-D_j}\bigr)\qquad(\beta_0>0).
\end{equation}
\end{lemma}

\begin{proof}
Expand according to which discrepancy intervals contain a parent jump. The \emph{empty branch}, with no parent jump in any discrepancy, has probability $e^{-D_j}$ (parents ring at rate one) and its operator is a contraction. In a nonempty branch take the last discrepancy interval containing a jump. After it, the empty discrepancies collapse to common factors (with no parent jump between them the two one-sided actions cancel), so the branch operator has the form $Y\,\widehat C(d')P_2\,Z\,\mathsf E$ with $Y$ a contraction and $Z$ a product of common conjugations. Two facts are used: $\mathsf E$ fixes class functions pointwise, since every factor is a conjugation by an element normalizing $\Gamma$; and $Z$ commutes with $\Pcl$ for the same reason. Fix a small $\eps>0$. If a unit vector $v$ has $\|(I-\Pcl)v\|\ge\eps$, then $\|\mathsf Ev\|^2\le1-(1-\rho_0^2)\eps^2$ by Lemma~\ref{lem:explicit}. Otherwise $\mathsf Ev=\Pcl v+O(\eps)$ and $Z\Pcl v=\Pcl Zv$, so $\|\widehat C(d')P_2Z\mathsf Ev\|\le\rho_1+O(\eps)$ with $\rho_1<1$ from Lemma~\ref{lem:translated}. Choosing $\eps$ small, every nonempty branch has norm at most $1-\beta_0$, and the triangle inequality over branches gives \eqref{eq:block}.
\end{proof}

For a face-free interval the same proof on linked $S_{24}$ uses a bounded leaf tour visiting the identity and each one-letter frame; the parent alphabet and its single-leaf conjugates generate linked $S_{24}$ (Lemma~\ref{lem:finite2}), and the even subgroup is $\Delta$.

\subsection{Full yield and higher moments}
Divide time into independent blocks of length $B_2/r$ for a large fixed $B_2$. Reserve a small final fraction of each block; in the earlier part select face-free singleton leaf cells on a fine fixed mesh. Given counts and marks their times are independent uniforms, and the expected lost fraction is arbitrarily small uniformly in $r\le1$ by refining the mesh. In the reserve use disjoint windows of fixed length for the prescribed suffix with gap lengths in fixed positive ranges; each succeeds with probability at least $cr$, so a block fails with probability at most $e^{-c'B_2}$. Using exactly $m_0=\lfloor(1-\zeta)B_2/r\rfloor$ candidates in accepted blocks, for any small $\xi>0$ the constants can be chosen so that, except with probability $Ce^{-crT}$,
\begin{equation}\label{eq:yield}
k\ge crT,\qquad U=km_0\ge(1-\xi)T,\qquad k\le rT/B_2,
\end{equation}
with $k$ the number of accepted blocks. For face-free intervals use fixed-length blocks: $k\ge cT$ and $U\ge cT$.

For a right-action $\Delta$-orbit label, equality on two copies is membership of $x^{-1}y$ in that subgroup; the centred test, restricted to the even component, has zero sign-conditional average. By \eqref{eq:block} the normalized one-parent coincidence probability is at most $\min\{a,1+Ce^{-cW}\}$ with $W=\sum_j\min(1,D_j)$, and with $a^2$ for full pairs. Averaging the $j$-th power of \eqref{eq:block} block by block, with $Z\sim\mathrm{Bin}(j,\beta_0)$ and $\E e^{-t|X-X'|}\le\min(1,C/t)$, gives the counterpart of \eqref{eq:centred}:
\begin{equation}\label{eq:centredslow}
\E\|\text{centred component on $j$ parents}\|^2\le C^j\min\bigl\{\rho_1^k,\ [e^{-cj}+(C/j)^{m_0}]^k\bigr\},\qquad0<\rho_1<1.
\end{equation}

\subsection{A uniform timing estimate with shrinking slack}

\begin{proposition}[Timing for $r\le1$]\label{prop:slowtiming}
On the integration intervals of Proposition~\ref{prop:entropy} for $0<r\le1$, \eqref{eq:timing} holds with $\Erow=O(1+N/\ell^{40})$.
\end{proposition}

\begin{proof}
\emph{Suffixes.} Divide the observation interval into $n_b=\lfloor T/b_0\rfloor$ search blocks and a remainder; on the integration intervals $D_0\log\ell-1\le n_b\le C\ell$ because $b_0\ge h$. Subdivide units into $10\lceil\ell^3\rceil$ cells of width $\Delta_0$. Reveal every face, every cell's leaf count and ordered marks, and all times except singleton leaf times in face-free cells. A unit \emph{qualifies} if it contains exactly the prescribed face in its third tenth and exactly the prescribed leaf in its seventh tenth and nothing else; this has probability at least $cr$ and is visible in the record. In each successful search block take the first qualifying unit and disclose its leaf time; successive selected units close successive intervals for \eqref{eq:block}. Disclose unused times in the terminal tail. All eligible times in the intervening intervals, including in failed blocks, remain independent and uniform on their cells.

\emph{Counts.} With $B_0$ large, each search block fails with probability below $10^{-4}$. Except with probability $O(\ell^{-50})$ (Chernoff with $D_0$ large and a union over $O(\ell)$ starts) at most $n_b/100$ blocks fail and the longest run of failures is at most $C_1\log\ell$. The number of eligible cells in each full block lies in $[(1-C_2\ell^{-3})b_0,2b_0]$, since the indicators have mean $\Delta_0e^{-(1+r)\Delta_0}$, at Chernoff cost $C\ell\exp(-cb_0/\ell^6)$.

\emph{Small discrepancy.} Let $D_i$ be the sum of absolute differences on the $i$-th closed interval and $W=\sum_i\min(D_i,1)$. On $W\ge R\log\ell$ the product of per-parent factors is at most $\exp(CN\ell^{-cR})\le\exp(CN/\ell^{42})$ for $R$ large. Otherwise discard the $p_0\le R\log\ell$ intervals with $D_i>1$; the remaining $U$ differences sum to at most $R\log\ell$, which by the density bound $2/\Delta_0$ and simplex volume has probability at most $(CR\ell^3\log\ell/U)^U$ for each choice of discarded set, and there are at most $2^{n_b}$ choices. Fix $K$ with $1+Ce^{-cK}<a^{1/2}$.

If $p_0\le K$, the discarded intervals and tail last at most $C_Kb_0\log\ell$ by the run bound, so $U\ge(1-C_2\ell^{-3})T-C_Kb_0\log\ell\ge(1-C_2\ell^{-3})(m-1)v+\tfrac{D_0}2b_0\log\ell$, using $T\ge t_0+(m-1)v$. As $U\ge h$, $\log(U/(CR\ell^3\log\ell))\ge\ell-7\log\ell$, and the negative logarithm of the simplex bound exceeds $(m-1)v(\ell-7\log\ell)+ch\ell\log\ell\ge L(m-1)+ch\ell\log\ell$, which absorbs $2^{n_b}a^{m-1}$.

If $p_0>K$, the collision factors multiply to at most $a^{(m-1)/2}$ since $W\ge p_0$. The discarded material meets only failed blocks, the remainder and at most $2(p_0+1)$ successful blocks, so $U\ge3T/4$ after enlarging $D_0$ in terms of $R$; the simplex exponent exceeds $L(m-1)/2+ch\ell\log\ell$.

Take logarithms after averaging the collision bound over parent histories and completions on each successful record, and charge unsuccessful records $L(m-1)$ each. The error in \eqref{eq:timing} is $O(1+N/\ell^{40})$. No simultaneous success over $m$ or over target depths is needed, because the deficits in \eqref{eq:taylor} are expectations.
\end{proof}

\begin{remark}
With fixed slack the same argument gives \eqref{eq:timing} with error $O(N^{1-\tau})$. When $\kappa\to0$ and $rT\asymp\ell$, so $T/A\to\infty$, the argument with $a^2$ in place of $a$ applies to entire rows and gives total conditional deficit $O(N^{2-\tau})$ by the chain rule.
\end{remark}

\section{From entropy to total variation when faces are frequent}\label{sec:smoothing}

In this section $r\ge\ell^4/N$. We use two fresh intervals of class length $u=h=N/\ell^2$. A \emph{positive submeasure} is a restriction of the actual path measure, of total mass at most one. Densities are taken with respect to normalized Haar measure on the current corner fibre, transported to the next fibre by each move; right averaging over any pair group stays inside the fibre. A graph on the depths is \emph{$d_0$-degenerate} if its vertices can be ordered so that each has at most $d_0$ earlier neighbours; its \emph{projection} keeps the pairs on its edges together with all own data.

\subsection{The own distributions}

\begin{lemma}[Own data]\label{lem:own}
Given the faces, the own data of different depths are independent. Let $\nu$ be the law of the own data of one depth after an interval of length $u$, given the faces, and $\pi_{\mathrm{own}}$ its uniform target on the fibre. Outside face-calendar probability $Ce^{-cu\min(1,r)}$,
\[
\bigl\|\nu/\pi_{\mathrm{own}}-1\bigr\|_\infty\le C\exp[-cu\min(1,r)].
\]
\end{lemma}

\begin{proof}
Use disjoint blocks of length $C/r$ that contain a prescribed two-face tour with three intervening legs and end legs of length at least $c/r$; each block succeeds with a fixed positive probability. In the moving frame the conjugated inner groups generate the full own factor (Lemma~\ref{lem:finite}(iii)). For $r\ge1$ a successful block has inner activity of order $1/r$, and the integrated-generator and energy estimate of Lemma~\ref{lem:collision} give an $L^2$ contraction $\exp(-c/r)$ off constants per successful block. For $r\le1$ each leg can range from a fixed minimum to infinity; compactify at the corresponding subgroup projection. Norm preservation in all three legs would require invariance under the generated group, so there is a fixed strict contraction per successful block. A binomial bound on the number of successful blocks, about $ru$ of them, gives $L^2$ error $C\exp[-cu\min(1,r)]$, and comparison of norms on the fixed finite own group gives the sup bound.
\end{proof}

\subsection{Projection bounds}
For $r\ge1$ take $d_0=\lfloor c_0u\rfloor$ with $c_0>0$ small; for $\ell^4/N\le r<1$ take $d_0=\lfloor N/\ell^5\rfloor$.

\begin{proposition}[One submeasure for all sparse graphs]\label{prop:projection}
On the first interval, outside a calendar event of probability $O(N^{-3})$, there is one positive submeasure of mass $1-O(N^{-3})$ whose projected density on \emph{every} $d_0$-degenerate graph is at most $1+O(N^{-2})$.
\end{proposition}

\begin{proof}
For a leaf $i$ and a nonempty set $S$ of parents, let $\beta_{i,S}$ be the centred density component of \S\ref{subsec:fixedslack}, computed from the leaf record and the histories of $S$ only. Its sup norm is at most its $L^2$ norm times $(a^2)^{|S|/2}$.

\emph{Summation.} Sum $\E\|\beta_{i,S}\|_\infty$ over leaves and parent sets with $1\le|S|=j\le d_0$, under the original parent prior. For $r\ge1$ use \eqref{eq:centred}: for $j\le u/\ell^2$ the combinatorial factor $(CNa)^j$ is $e^{o(u)}$ and $e^{-cu}$ wins; for larger $j$, $\log j\ge\ell-4\log\ell$ and, as $U\ge(1-\zeta)u$ and $j\le c_0u$, the factor $(C/j)^{U/2}$ beats $(CNa)^j/j!$ once $c_0$ is small. For $\ell^4/N\le r<1$ use \eqref{eq:centredslow} with $k\ge cru\ge c\ell^2$ and $U\asymp u$: for bounded $j$ the factor $\rho_1^{k/2}$ beats $N^j$; for $j$ above a large constant split $[e^{-cj}+(C/j)^{m_0}]^k\le2^k(e^{-cjk}+(C/j)^{U})$, where the first term pays for $(CN)^j$ because $k/\ell\to\infty$ and the second is at most $e^{-cU}$, using $d_0\ell=o(U)$. In both ranges the sum decays faster than any power of $N$.

\emph{Retention.} Require every leaf record to succeed and $\sum_{1\le|S|\le d_0}\|\beta_{i,S}\|_\infty\le N^{-3}$ for every leaf $i$. By the expectation bound and Markov's inequality this retains mass $1-O(N^{-3})$ outside a calendar event of probability $O(N^{-3})$.

\emph{All graphs at once.} Fix a $d_0$-degenerate graph and an ordering in which leaf $i$ has earlier-neighbour set $D_i$, $|D_i|\le d_0$. Conditional on all earlier histories, the edges from $i$ to $D_i$ depend only on the leaf's completion and the histories of $D_i$, and expanding with the commuting coordinate averages gives the row density as $1+\sum_{\emptyset\ne S\subseteq D_i}\beta_{i,S}$. The \emph{local test} $\sum_{\emptyset\ne S\subseteq D_i}\|\beta_{i,S}\|_\infty\le N^{-3}$ is implied by the global retention test and sees only earlier histories and the leaf's own record. Dominate the retention indicator by the product of local tests and integrate backwards from the last row: each row costs at most $1+N^{-3}$ relative to its pair reference, pointwise in the earlier histories. Its own data, fixed by its record, are charged with the unconditional own law given faces, which by Lemma~\ref{lem:own} has pointwise relative error $N^{-4}$ on typical calendars. Iterating over $N$ rows gives $(1+N^{-3})^{2N}=1+O(N^{-2})$. No union over orderings is taken.
\end{proof}

\subsection{Eliminating large supports}
Let $P_e$ be right averaging over $J_e$ and, for a set $S$ of edges, $Q_S=\prod_{e\in S}(I-P_e)\prod_{e\notin S}P_e$. These orthogonal projections commute with all moves (each $J_e$ is normal), and $\sum_SQ_S=I$.

For a matching $M$ the positive inner generator $A$ dominates $c\sum_{e\in M}(I-P_{\Delta_e})$: split the depth generators among disjoint pairs and compare squared displacements of bounded commutator words (Lemma~\ref{lem:finite}(i)). For a graph $B$ of maximum degree at most $d$, greedy edge colouring into at most $2d$ matchings gives $A\ge A_B:=\frac cd\sum_{e\in B}(I-P_{\Delta_e})$.

\emph{Commutation.} Each $P_{\Delta_e}$ commutes with $A$, because inner letters act on the pair $e$ by elements $(v,v)$ normalizing $\Delta_e$; hence $A_B$ commutes with $A$, and therefore $e^{-tA}=e^{-tA_B}e^{-t(A-A_B)}$ with $e^{-t(A-A_B)}$ a contraction commuting with $e^{-tA_B}$. This is what allows a comparison heat to be extracted from each inner leg.

\begin{lemma}[Matching contraction]\label{lem:matching}
On a segment consisting of an inner leg, a single face, and an inner leg, each of length at least $h_0$, and for $B\subseteq S$ of maximum degree $d$,
\begin{equation}\label{eq:matching}
\bigl\|\text{segment operator on the range of }Q_S\bigr\|\le\exp\bigl[-c|B|\min(1,h_0/d)\bigr].
\end{equation}
\end{lemma}

\begin{proof}
By the commutation remark the segment operator is $Y\,e^{-h_0A_B}R_fe^{-h_0A_B}\,Y'$ with $Y,Y'$ contractions commuting with $Q_S$, and $\|e^{-h_0A_B}R_fe^{-h_0A_B}\|=\|R_f^{-1}e^{-h_0A_B}R_f\,e^{-h_0A_B}\|$. The two operators are functions of $P_{\Delta_e}$ and $P_{f^{-1}\Delta_ef}$, $e\in B$. Restricted to the right action of $\prod_{e\in B}J_e$ the regular representation is a sum of regular copies, on which these operators are tensor products over $e\in B$. On each factor, off $J_e$-invariants, the complements of the two projections sum to a positive definite operator because $\langle\Delta_e,f^{-1}\Delta_ef\rangle=J_e$ (Lemma~\ref{lem:finite}(ii)). First-order expansion for short legs and contraction for long ones give a factor $\exp[-c\min(1,h_0/d)]$ per edge, and the factors multiply.
\end{proof}

\begin{lemma}[Covering random graph]\label{lem:cover}
Let $d=\lfloor d_0/32\rfloor$. For each edge set $S$ choose a maximal subgraph $B\subseteq S$ of maximum degree $d$ and write $b_S=|B|$. There is one random $d_0$-degenerate graph $\mathsf R$ with
\begin{equation}\label{eq:cover}
\Pr(S\subseteq\mathsf R)\ge(cd_0/N)^{3b_S}\qquad(b_S<c'd_0^2).
\end{equation}
\end{lemma}

\begin{proof}
Choose hubs independently at rate $d_0/(64N)$, conditioned on at most $d_0/8$ hubs, and include all edges incident to hubs. Independently each vertex chooses $\lfloor d_0/4\rfloor$ distinct neighbours uniformly. Every induced subgraph of the chosen-neighbour graph has average degree at most $d_0/2$, so putting hubs first and ordering the rest by successive deletion of low-degree vertices shows $\mathsf R$ is $5d_0/8$-degenerate. By maximality of $B$, the saturated vertices of $B$ (degree $d$) cover $S\setminus B$, and there are at most $2b_S/d\le64c'd_0$ of them; they are all hubs with probability at least $(cd_0/N)^{2b_S/d}$ for $c'$ small. Orient $B$ arbitrarily and require the chosen neighbours to include all out-neighbours, which costs at most $(cd_0/N)^{b_S}$.
\end{proof}

If a subdensity $f$ has squared projected norms at most $1+o(1)$ on all graphs of this type, averaging over $\mathsf R$ gives $\sum_{b_S<c'd_0^2}(cd_0/N)^{3b_S}\|Q_Sf\|_2^2\le1+o(1)$. If also $\|f\|_\infty\le e^M$, then after $j'$ disjoint good faces with leg length $h_0$ in a further interval, Lemma~\ref{lem:matching} bounds the total nonempty energy by
\begin{equation}\label{eq:energy}
(1+o(1))\,e^{-cv_0+3\log(N/(cd_0))}+e^{M-c''v_0d_0^2},\qquad v_0=j'\min(1,h_0/d),
\end{equation}
when the first exponent is negative (use $b_S\ge1$ in the first sum and $\|f\|_2^2\le e^M$ in the second).

\begin{proposition}[Upper bound for frequent faces]\label{prop:fastupper}
For $r\ge\ell^4/N$, outside calendar probability $O(\ell^{-2})$ the conditional total variation distance at class time $LA+Ch\log\ell$ is $O(\ell^{-1})$.
\end{proposition}

\begin{proof}
\emph{$r\ge1$.} At the end of Proposition~\ref{prop:entropy} trim the conditional law at log density $M=N^2/\ell^6$; since $\E(\log f)_+\le D+1$, the lost mass is $O(\ell^{-4})$ in mean. Convolve with the retained submeasure of Proposition~\ref{prop:projection} on the first interval; the cap and the projection bounds persist, by positivity and because projected densities are translated, not changed, by left multiplication. On the second interval, for a support $S$ with maximum matching of size $k$ use \eqref{eq:matching} with $d=1$: blocks of length $3/r$ with exactly one face in the middle third give $\gg ru$ disjoint segments with $h_0=1/r$, so the contraction is $e^{-cuk}$. For $1\le k\le d_0/4$, a uniform $d_0$-hub graph covers $S$ with probability at least $(d_0/2N)^{2k}$ because the matching endpoints form a vertex cover; averaging and summing the geometric series makes these contributions negligible. For $k>d_0/4$ use $e^{M-cud_0}=o(1)$, since $ud_0=c_0N^2/\ell^4\gg M$.

\emph{$\ell^4/N\le r<1$.} Start from Proposition~\ref{prop:entropy} and trim at $M=N^2/\ell^{24}$, losing $O(\ell^{-6})$ in mean. After the projection step, \eqref{eq:energy} has $v_0\ge c\min(ru,u/d)\ge c'\ell^2$, so its first term is smaller than any power of $N$, and its second is negligible since $v_0d_0^2\ge cN^2/\ell^8\gg M$.

In both ranges the good-face counts fail with probability at most $Ce^{-cru}$. Outside probability $O(\ell^{-2})$ the final subdensity has mass $1-O(\ell^{-2})$ and squared norm $1+O(N^{-2})$, the empty support included (Lemma~\ref{lem:own}). A subdensity of mass $1-\delta$ has squared $L^2$ distance from one equal to its squared norm minus one plus $2\delta$; Cauchy--Schwarz and restoring the mass give TV $O(\ell^{-1})$. The time used is $LA+O(h\log\ell)$, since $1/r\le h$ here. The corner walk has run for at least $c\ell^3$ face units, which handles the unconditional distance.
\end{proof}

\section{Rare faces, the stopping time, and the proofs of Theorems \ref{thm:uniform}--\ref{thm:conditional}}\label{sec:slow}

\subsection{The single-depth decay estimate}
On $\Omega=S_{24}\times S_{24}$ (diagonal centres, wings) let $P$ average the own inner subgroup, of order $q_0=2^{22}\,12!$. Let $V$ be the orthogonal complement of the constants and the diagonal-centre sign. For i.i.d.\ uniform signed faces $f_i$ put $M_j=(PR_{f_1}P\cdots R_{f_j}P)|_V$. Section~\ref{sec:spectral} proves that for absolute constants $c,\delta>0$,
\begin{equation}\label{eq:owndecay}
\Pr\bigl\{\|M_j\|>e^{-(\gamma/2+\delta)j}\bigr\}\le Ce^{-cj}.
\end{equation}
The strict inequality in the exponent is essential. With independent Haar inner increments before, between and after the faces, let $\nu_j$ be the own law given the face word; its diagonal sign is prescribed, and $\|M_j\|_{HS}^2=2\chi^2(\nu_j\|\pi_{\mathrm{sign}})$, since all convolution rows have the same length and the two discarded characters contribute two units. Hence $\chi^2(\nu_j\|\pi_{\mathrm{sign}})\le C\|M_j\|^2$.

Let $J=\lceil\ell/\gamma\rceil=\lceil c_*\ell\rceil$ and
\begin{equation}\label{eq:WN}
W_N=\max\{LA,\ U_J/r\}.
\end{equation}
For $k=\lceil C_5\log\ell\rceil$ with $C_5$ large, deterministically, $j\le J-k\Rightarrow\gamma j\le\ell-5\log\ell$ and $j\ge J+k\Rightarrow\gamma j\ge\ell+5\log\ell$. For $j\ge J$, \eqref{eq:owndecay} gives $N\chi^2(\nu_j\|\pi_{\mathrm{sign}})\le Ce^{-2\delta\ell/\gamma}$ except with probability $O(e^{-c'\ell})$, since $e^{-\gamma J}\le1/N$. Also $U_{J+k}-U_{J-k}\le C_6\log\ell$ outside probability $O(\ell^{-4})$.

\subsection{The ideal gap law}
Write $(x,y)$ for the two permutations of a pair, with relative coordinate $xy^{-1}$ and linked coordinate $y$. A face acts on a pair by $(x,y)\mapsto(xf_1,yf_2)$, so the relative coordinate becomes $xy^{-1}\cdot y(f_1f_2^{-1})y^{-1}$, and $f_1f_2^{-1}$ has cycle type $(4,4,1^{16})$, a class that does not split in $A_{24}$. With independent Haar inner increments in the gaps, the linked coordinates given the own data are uniform with prescribed signs after each gap, so each face multiplies every relative coordinate by an independent uniform conjugate of its relative element, and the next gap erases the linked coordinates again. Denoting inner Haar measure by $\mathsf U$,
\begin{equation}\label{eq:ideal}
\mathsf U*\delta_f*\mathsf U=C_**B_f,
\end{equation}
where $C_*$ is the product of the central class laws and $B_f$ is a probability on the base with the same own and corner action. The standard character ratio of the class is $15/23$, which is the largest absolute value over nontrivial irreducible characters (\S\ref{sec:finite}); thus each relative class walk has nonconstant squared norm at most $(a-1)\rho^{2j}$ after $j$ faces, $\rho=15/23$.

\emph{Range.} Assume $0<r\le\ell^4/N$ and put $T_{\max}=C_7(A+\ell/r)$, $H_*=N/\ell^9$ and $d_0=\lfloor c_0H_*/\ell\rfloor$. Up to $T_{\max}$ there are at most $C_8\ell^3$ faces except with probability $O(e^{-c\ell})$, and since $rH_*\le\ell^{-5}$, all the first $C_8\ell^3+2$ gaps have length at least $2H_*$ except with probability $O(\ell^{-2})$. When all gaps up to an observation, including the terminal one, have length at least $H_*$, the ideal law is accurate up to $O((j+1)e^{-cH_*})$ in total variation on any single own coordinate or any one or two pairs, by exponential convergence of the projected inner heat on finitely many finite images.

\subsection{The lower bound}
Let $\Sigma$ be the sum over pairs of the standard character (fixed points minus one) of the relative permutations. Under the conditional law with $j\le J-k$ faces and long gaps, $\E\Sigma=23\binom N2\rho^j+o(1)\ge cN\ell^5$ and $\operatorname{Var}\Sigma=O(N^2)$ by the two-pair accuracy; under Haar measure $\E\Sigma=0$ and $\operatorname{Var}\Sigma=O(N^2)$. The test $\{\Sigma>N\ell^2\}$ has Haar probability $O(\ell^{-4})$ and conditional probability $1-O(\ell^{-4})$, and it does not use the calendar. Observing at $T_-=U_{J-k}/r+H_*$ shows that the conditional distance there is $1-O(\ell^{-4})$ on typical calendars; earlier distances are at least as large.

\subsection{One retained path measure and a stopping time}
For an inner gap of length at least $H_*$ there is a positive submeasure of mass $1-O(e^{-cH_*})$ with density at most $1+O(e^{-cH_*})$ relative to projected inner Haar measure on every $d_0$-degenerate graph: use its first $H_*$ units, the face-free versions of \eqref{eq:block}--\eqref{eq:centredslow} with fixed blocks and full linked labels, and the backward integration of Proposition~\ref{prop:projection}. Conversion to sup norm and the sum over subsets cost $\exp(O(d_0\ell))=\exp(O(c_0H_*))$, absorbed for $c_0$ small. Convolution with the rest of the gap preserves the bound. Stop at
\[
S=\max\{T_a,\ U_{J+k}/r+H_*\},
\]
a stopping time for the face process.

\begin{proposition}[Upper bound for rare faces]\label{prop:slowupper}
For $0<r\le\ell^4/N$, outside calendar probability $O(\ell^{-2})$, the conditional total variation distance is $O(\ell^{-1})$ from class time $S+C_9\log\ell/r\le W_N+Cw$ onward.
\end{proposition}

\begin{proof}
With failure $O(\ell^{-2})$ all gaps through $S$ have length at least $H_*$, and $S$ and the following interval lie below $T_{\max}$. Restrict every gap through $S$ by the common submeasure, losing mass $O((j+1)e^{-cH_*})$. On each $d_0$-degenerate graph $\mathsf D$ the projected sublaw is dominated by the ideal law times $1+O((j+1)e^{-cH_*})$, and the ideal law has independent own samples, independent relative class walks and uniform linked coordinates given signs, so its squared density norm is at most
\begin{equation}\label{eq:idealnorm}
\bigl(1+O((j+1)e^{-cH_*})\bigr)\,\bigl[1+(a-1)\rho^{2j}\bigr]^{|\mathsf D|}\,\bigl[1+\chi^2(\nu_j\|\pi_{\mathrm{sign}})\bigr]^N .
\end{equation}
For $j\ge J+k$, $N^2\rho^{2j}\le\ell^{-10}$ and $N\chi^2\le C\ell^{-10}$, so \eqref{eq:idealnorm} is $1+O(\ell^{-10})$. Trim the same submeasure where the conditional log density at $S$ exceeds $M=N^2/\ell^{24}$; by Proposition~\ref{prop:entropy} and monotonicity the expected loss is $O(\ell^{-6})$, and the bound \eqref{eq:idealnorm} is preserved by domination. In a further $C_9\log\ell/r$ units there are at least $cC_9\log\ell$ single-face segments with legs at least $1/r\gg d_0$, except with probability $O(\ell^{-3})$. Since $\log(N/d_0)=10\log\ell+O(1)$, choosing $C_9$ large makes \eqref{eq:energy} at most $O(\ell^{-4})$, using $d_0^2\asymp N^2/\ell^{20}\gg M$. The empty projection is bounded by \eqref{eq:idealnorm}, and Cauchy--Schwarz gives TV $O(\ell^{-1})$ after restoring mass. Finally $S+C_9\log\ell/r\le W_N+Cw$ because $T_a\le LA+Cw$, $U_{J+k}-U_J=O(\log\ell)$ with high probability and $H_*\le h$.
\end{proof}

\subsection{Counting and the comparison of the two clocks}
Gauge all faces to the end of the word. Each inner letter then has at most $CN$ possibilities including its bounded frame, the number of inner letters by class time $T$ is Poisson with mean $NT$, and the terminal frame has boundedly many values. If $T\le LA-C_3h$ with $C_3$ large, count words up to the mean plus $N\ell$ (Chebyshev tail $O(\ell^{-3})$): they reach at most
\[
\exp\bigl\{(NT+N\ell)(\ell+C)\bigr\}\le\exp\bigl(LN^2-\Omega(N^2/\ell)\bigr)
\]
endpoints, a negligible fraction under full or compatible Haar measure, uniformly in the calendar.

\begin{proposition}[Comparison with the face arrival time]\label{prop:compare}
For a sufficiently large fixed $C$, uniformly in $T\ge0$ and $0<p<1$,
\begin{equation}\label{eq:compare}
\Pr(W_N>T+Cw)-O(\ell^{-1})\le d\bigl((N+r)T\bigr)\le\Pr(W_N>T-Cw)+O(\ell^{-1}).
\end{equation}
Outside calendar probability $O(\ell^{-2})$, the conditional distance is at least $1-O(\ell^{-1})$ up to $W_N-Cw$ and at most $O(\ell^{-1})$ from $W_N+Cw$ on.
\end{proposition}

\begin{proof}
For $r\ge\ell^4/N$, $U_J/r\le C\ell/r\le CN/\ell^3\ll LA$ with probability $1-O(e^{-c\ell})$, so $W_N=LA$; use counting and Proposition~\ref{prop:fastupper}. For smaller $r$ the conditional assertions follow from counting, the observation at $T_-$ and Proposition~\ref{prop:slowupper}, since arrival times within $k$ marks of $J$ differ by $O(\log\ell)$ face units, with monotonicity along the calendar. For the ordinary upper bound integrate the conditional estimate and add the distance of the finite corner chain to Haar measure, which is $e^{-c\ell}$ once $rT\ge\ell/(2\gamma)$; before that the upper probability in \eqref{eq:compare} is already $1-O(e^{-c\ell})$. For the ordinary lower bound, counting suffices up to $LA-C_3h$. At a later deterministic time $T$, the event $W_N>T+Cw$ forces fewer than $J-k$ faces by time $T$ on the spacing event, and the calendar-free test $\Sigma$ applies; integrate its success probability and subtract its Haar probability. Beyond $T_{\max}$ the lower probability is negligible and the upper bound follows by monotonicity.
\end{proof}

Since $U_J/\ell\to c_*$ in probability and $w=o(\max(A,\ell/r))$ uniformly, \eqref{eq:compare} proves cutoff at \eqref{eq:tstar}.

\subsection{Fixed steps}
For the discrete chain, the character $\chi=s_0\prod_is_i$ is $-1$ on every move (outer turns act by a four-cycle on corners and two four-cycles on each wing depth; inner turns by one four-cycle on one wing depth), and inverse moves give returns in two steps, so the period is exactly two. Let $\pi_n$ be uniform on $\{\chi=(-1)^n\}$ and $d_n$ the distance to it, which is nonincreasing. For $n=t+s$ with $\sqrt t=o(h_{\mathrm{cmp}})$, $h_{\mathrm{cmp}}=o(s)$, let $K\sim\mathrm{Poi}(t)$ and, for $0\le f\le1$, $g(x)=P^{m(x)}f(x)$ with $m(x)\in\{\lfloor s\rfloor,\lfloor s\rfloor+1\}$ chosen by parity, so $\pi g=\pi_nf$. On $|K-t|\le h_{\mathrm{cmp}}$, $P^{n-K}f(X_K)$ differs from $g(X_K)$ by at most $\sum_{|j-s|\le h_{\mathrm{cmp}}+3}|(P^{j+2}-P^j)f(X_K)|$, whose $\pi$-mean is $O(h_{\mathrm{cmp}}/s)$ since $\|(I-P^2)P^j\|_{2\to2}\le C/j$. This gives $d_n\le d(t)+O(h_{\mathrm{cmp}}/s+t/h_{\mathrm{cmp}}^2)$ and $d(n+s)\le d_n+\Pr\{\mathrm{Poi}(n+s)<n\}+\tfrac12e^{-2(n+s)}$. Take $s\asymp(N+r)w$ and $h_{\mathrm{cmp}}=\ell\sqrt{t_*}$; since $t_*\le C(N+r)(h+1/r)\ell$ and $(N+r)h\ge N^2/\ell^2$, $h_{\mathrm{cmp}}/s=o(1/\ell)$, and \eqref{eq:compare} transfers to fixed steps.

\subsection{The normal profile}
$U_J$ is a sum of $J$ independent mean-one exponentials, so
\begin{equation}\label{eq:BE}
\sup_z\bigl|\Pr\{U_J>c_*\ell+z\sqrt{c_*\ell}\}-(1-\Phi(z))\bigr|\le C/\sqrt\ell,
\end{equation}
by Stirling's formula for the Gamma density on $|z|\le J^{1/8}$ and exponential Markov bounds outside. The upper-tail $x$-quantile of $U_J$ is $c_*\ell+z_x\sqrt{c_*\ell}+O_x(1)$, and the density there is at least $c'_x/\sqrt\ell$. Taking $T=\max\{LA,q_{N,x}/r\}\pm(Cw+1/r)$ in \eqref{eq:compare}, the margins $c'_x/\sqrt\ell$ dominate the comparison errors, which proves \eqref{eq:quantile} on either side of the jump created by the maximum.

With $b_N=(rLA-c_*\ell)/\sqrt{c_*\ell}=(L\kappa-c_*)\sqrt\ell/c_*$ and $t(z)=(c_*\ell+z\sqrt{c_*\ell})/p$: if $b_N\to-\infty$ then $\kappa$ is bounded, $rw=(1+\kappa)\log\ell$, both arguments in \eqref{eq:compare} lie on the face branch, and \eqref{eq:BE} gives $d(t(z))=1-\Phi(z)+O_z(\log\ell/\sqrt\ell)$. If $b_N\to b$ the limit is $1$ for $z<b$ and $1-\Phi(z)$ for $z>b$. If $b_N\to+\infty$ the entropy term fixes the centre up to $O_x((N+r)h\log\ell)$. This proves Theorems~\ref{thm:speed} and \ref{thm:conditional} for even sides, given \eqref{eq:owndecay}, and Theorem~\ref{thm:uniform} for even $n$.

\begin{remark}[Untrimmed second moment]
For $r\ge1$ the untrimmed conditional $L^2$ distance mixes only on the scale $N$: the event that no inner clock rings gives an atom of mass $e^{-NT}$, whence $1+d_{2,\cF}^2\ge Q^Na^{N(N-1)}e^{-2NT}$. This is why a direct second-moment method cannot give \eqref{eq:quantile} and why the truncation of \S\ref{sec:smoothing} is needed.
\end{remark}

\section{Wings and diagonal centres mix strictly faster}\label{sec:spectral}

We prove \eqref{eq:owndecay}. A single labelled diagonal centre has no surviving mean-zero mode after an ideal inner gap (its inner orbit has size $24$); the wings need a sharper estimate.

\subsection{One labelled wing}
Inner Haar measure averages over the four wing positions with a fixed signed inner axis, so a single labelled wing reduces to six labels; the compressed matrix $A_i$ of face $i$ averages the identity and the corresponding quarter rotation. On mean-zero functions even under axis reversal the matrices project onto the three lines spanned by $e_j-\frac13\mathbf 1$ in $\mathbb R^3$, whose unit vectors have absolute inner product $\frac12$; axis changes have frequency $\frac23$, so this part decays with exponent $\frac23\log2>\frac{11}{50}$.

On functions odd under axis reversal take a unit $x\in\mathbb R^3$, $p_j=x_j^2$, $a=\sum_{j<k}p_jp_k$, $b=p_1p_2p_3$. A face of axis $j$ fixes $x_j$ and maps $(x_k,x_l)\mapsto((x_k\pm x_l)/2,(x_l\mp x_k)/2)$, so $\|A_ix\|^2=(1+p_j)/2$, and after normalization
\[
a_j=\frac{2p_j(1-p_j)+(p_k-p_l)^2/4}{(1+p_j)^2},\qquad b_j=\frac{p_j(p_k-p_l)^2}{2(1+p_j)^3}.
\]
The mean one-step loss is $Q=\E[-\log\|A_ix\|]=\frac16\log\frac{8}{2+a+b}$. Using the tangent at $2+a+b=\frac{11}5$ and $\log t\ge1-1/t$ at $t=\frac{40}{11}(\frac{15}{23})^3$,
\[
Q-\frac\gamma2\ \ge\ \frac{29}{810000}+\frac7{5000}-\frac5{66}\Bigl(a+b-\frac15\Bigr).
\]
With $H(a,b)=\frac{11}{50}a^2-\frac3{20}a-\frac3{10}b$ one has
\begin{equation}\label{eq:drift}
\frac7{5000}-\frac5{66}\Bigl(a+b-\frac15\Bigr)+\frac13\sum_jH(a_j,b_j)-H(a,b)\ \ge\ 0 .
\end{equation}
Indeed, by symmetry write $p=(u+v+w,\,v+w,\,w)/S$ with $u,v,w\ge0$, $S=u+2v+3w>0$, and multiply the left side of \eqref{eq:drift} by $S^4\prod_j(S+Sp_j)^4$: the result is a homogeneous polynomial of degree $16$ in $(u,v,w)$ all of whose $153$ coefficients are positive, the smallest being $79/6875$. Thus the log loss plus the change of the bounded potential $H$ has conditional mean at least $\gamma/2+29/810000$. The increments are bounded ($\|A_ix\|^2\ge\frac12$), and the martingale strong law, telescoping $H$, bounds the asymptotic loss per face below for every vector, hence for the operator norm; for products in chronological order apply the argument to transposes, which have the same law.

For the upper bound, $0\le a+b\le\frac{10}{27}$ gives $Q\le\frac{29}{125}-\frac9{128}(a+b)$, using $\log2<\frac{87}{125}$ and $\log(1+t)\ge t/(1+t)$; the same substitution shows that
\[
\frac{11}{50}-\frac{29}{125}+\frac9{128}(a+b)+H(a,b)-\frac13\sum_jH(a_j,b_j)\ge0,
\]
with $153$ positive coefficients, smallest $23/375$. Hence the odd-mode exponent lies in $[\gamma/2+29/810000,\ 11/50]$. Both bounds hold with exponentially small failure probability for any fixed relaxation of the endpoints, by the bounded-difference martingale inequality and a union over three basis vectors.

\subsection{Reduction to the wing permutation}
We show that $\|M_j\|$ equals the norm of the compressed wing product off constants. Let $W=C_4^6\le S_{24}$ rotate the six four-point wing orbits independently, $P_W$ its Haar projection, $f^w$ the wing part of a face. Pair the $24$ diagonal centres by reversing the boundary coordinate; let $K=C_2\wr S_{12}$ be the stabilizer of this matching, $\sigma$ the sign on points and $\tau$ the sign on pairs. Each inner generator acts evenly on centres, permutes four pairs cyclically and turns one wing orbit by a four-cycle, so the own inner subgroup is $\{(g,w)\in K\times W:\sigma(g)=1,\ \tau(g)=\sgn(w)\}$, whose order $2^{22}\,12!$ matches Lemma~\ref{lem:finite}(iii). Expanding the sign constraints,
\[
P=\sum_{e,b\in\{0,1\}}P_{K,\sigma^e\tau^b}\otimes P_{W,\sgn^b}.
\]
A face acts on centres by a four-cycle meeting four different pairs; the matching and its translate form one alternating octagon plus eight untouched pairs. For $k\in K\cap fKf^{-1}$, $P_{K,\xi}R_fP_{K,\xi'}=0$ unless $\xi(k)=\xi'(f^{-1}kf)$; the untouched pairs force $\xi=\xi'$, and the reflection $i\mapsto1-i\pmod 8$ of the octagon preserves both matchings while swapping one pair of edges of one colour and two of the other, so the block signs disagree and both slots with $b=1$ vanish. Multiplication by the total sign intertwines the two slots with $b=0$ up to $\sigma(f)$. It remains to bound $P_KR_fP_K$ off constants.

On an irreducible representation of $S_{24}$ with character $\chi$ and dimension $d_\chi$, $P_KR_gP_K$ on $K$-fixed vectors depends only on the double coset $KgK$, and two matchings are classified up to common relabelling by the lengths of the alternating cycles of their union. For a single $k$-cycle ($k=2,3,4$) let $s$ be half the length of its unique nontrivial alternating cycle ($0$ if none); the counts $n_{ks}$ are
\[
\begin{array}{c|cccc}
k\backslash s&0&2&3&4\\\hline
2&12&264&0&0\\
3&0&528&3520&0\\
4&132&264&15840&47520
\end{array}
\]
The class sum of $k$-cycles acts by $\bigl(\sum_sn_{ks}\bigr)\chi((k))/d_\chi$; compressing these sums in the order $k=2,3,4$ shows that the double-coset operators for $s=2,3,4$ are scalars $z_s$ on the fixed space (whatever its dimension), with $z_0=1$ and $\sum_sn_{ks}z_s=(\sum_sn_{ks})\chi((k))/d_\chi$. A face has relation $s=4$. Over all nontrivial irreducibles with nonzero $K$-fixed space, $\max|z_4|=43/66$.

The two one-dimensional centre representations leave exactly the mean-zero wing operator on $V$, up to sign; all others have norm at most $(43/66)^j$. On odd functions of a single wing each three-dimensional face matrix has $|\det|=\frac12$, so the wing norm is at least $2^{-j/3}>(43/66)^j$. This proves the reduction.

\subsection{Three labelled wings}
By branching, $\operatorname{Ind}_{S_{21}}^{S_{24}}1$ contains exactly the shapes with first row at least $21$, with the trivial representation once and the standard three times. On $W$-invariant functions of ordered triples let $Q_3=\E_fU_fU_f^*$ with $U_f$ the compressed face. On the invariant part of each standard copy $Q_3$ has eigenvalues $\frac23$ (three times) and $\frac12$ (twice). The exact calculation
\begin{equation}\label{eq:trace31}
0\le\tr(Q_3^{16})-1-3\bigl[3(\tfrac23)^{16}+2(\tfrac12)^{16}\bigr]<(\tfrac{31}{50})^{16}
\end{equation}
(the left middle quantity lies in $(4.1904,4.1906)\cdot10^{-4}$; there are $426$ $W$-orbits of triples, $36$, $270$ and $120$ of sizes $4,16,64$) shows that every other shape with first row at least $21$ has second-moment multiplier below $31/50$.

\subsection{The remaining shapes}
Let $A_i$ be the eight wing positions on the two signed inner levels of axis $i$, and on the other $16$ positions let $H=C_4^4$ be the inner rotations, $g$ the face permutation, $K=gHg^{-1}$ and $D=P_HP_KP_H$. Since $U_fU_f^*\le D$, it suffices to bound $D$ on irreducibles $\mu\vdash16$:
\begin{gather*}
\|D\|=1\ \ (\mu=(16)),\qquad\|D\|=\tfrac12\ \ (\mu=(15,1)),\\
\|D\|\le\sqrt{9/32}\ \ (\mu_1\le14),\qquad\|D\|\le\tfrac{83}{200}\ \ (8\le\mu_1\le14).
\end{gather*}
The first two follow from $(I+C)/2$ for a four-cycle $C$. For the others, $\|D\|^2\le\tr D^2=256^{-4}\sum_{h_1,h_2\in H,k_1,k_2\in K}\chi_\mu(h_1k_1h_2k_2)$; the largest value for $\mu_1\le14$ is $9/32$ at $(14,2)$; for $8\le\mu_1\le14$ excluding $(14,2)$ it is $51/256$ at $(13,1,1,1)$, and excluding that too it is $11/64<(83/200)^2$. For $(13,1,1,1)$, $\operatorname{rank}P_H=13$ and $\tr D=\frac54$, and $t^2+(\frac54-t)^2/12\le\frac{51}{256}$ forces $t<\frac{83}{200}$. For $(14,2)$ the action on ordered pairs (24 inner orbits) gives the spectrum $1^{[1]},(\frac12)^{[4]},(\frac5{16})^{[2]},(\frac14)^{[3]},(\frac18)^{[2]},(\frac1{16})^{[6]},0^{[6]}$, and trivial and standard copies account for everything above $\frac5{16}$.

For $\lambda\vdash24$ with $\lambda_1\le15$, restriction to $S_{A_i^c}$ has no trivial constituent and $\sqrt{9/32}<16/25$ suffices. For $16\le\lambda_1\le20$ let $T_i,S_i$ project onto the trivial and standard isotypic parts for $S_{A_i^c}$; then
\[
Q\le\tfrac{83}{200}I+\tfrac13\sum_{i=1}^3\bigl(\tfrac{117}{200}T_i+\tfrac{17}{200}S_i\bigr),
\]
and the sampling estimate below gives $\|T_iT_j\|\le\frac1{26}$, $\|T_iS_j\|\le\frac{291}{1000}$ for $i\ne j$. \emph{Sampling estimate:} for disjoint uniform ordered samples of sizes $a',b'$ from $n'$ points and functions orthogonal to all functions of fewer than $k$ sample entries, the inner product is at most the product of norms times $\bigl((a')_k(b')_k/((n'-a')_k(n'-b')_k)\bigr)^{1/2}$; apply it with $(24,8,8,4)$, and with $(24,8,9,4)$ and $(23,7,8,3)$ together with $\sum_{x\notin A_j}E_{j,x}=16T_j+\frac{16}{15}S_j$. Writing the weighted sum as $D_0D_0^*$, the blocks of $D_0^*D_0$ have norms at most $\frac{63}{100}$, $\frac{51}{200}$ and off-diagonal $<\frac{13}{100}$, so $\|D_0^*D_0\|<\frac{672}{1000}$ and
\begin{equation}\label{eq:Qbound}
\|Q\|\le\tfrac{83}{200}+\tfrac{672}{3000}=\tfrac{639}{1000}<\tfrac{16}{25}<\tfrac{15}{23}.
\end{equation}

\subsection{Conclusion}
On shapes with $\lambda_1\le20$ the expected squared Hilbert--Schmidt norm of a product of $j$ independent compressed faces is at most the dimension times $(16/25)^j$, by conditioning on the last factor; on the other shapes except trivial and standard, the multiplier is $31/50$. Since $-\frac12\log\frac{16}{25}=\log\frac54>\frac{11}{50}$, Markov's inequality bounds these modes by $e^{-(11/50+\eta)j}$ except with probability $Ce^{-cj}$. The subadditive ergodic theorem \cite{Kingman} gives the existence of the odd exponent, and
\[
\tfrac12\log\tfrac{23}{15}+\tfrac{29}{810000}\le\lambda_{\mathrm{own}}=-\lim_j\tfrac1j\log\|M_j\|\le\tfrac{11}{50}\quad\text{a.s.}
\]
Taking $\delta=10^{-5}$ proves \eqref{eq:owndecay}.

\section{Odd cubes}\label{sec:odd}

Let $n=2N+3$, with coordinates from $-(N+1)$ to $N+1$ including $0$. Deleting every position with a zero coordinate gives exactly the even cube of side $2N+2$. In class time each nonzero inner magnitude has rate one and the middle layers have aggregate rate $\eta=\frac12$ (any fixed $\eta$ in a compact subinterval of $(0,\infty)$ works); $m=N+\eta$.

\subsection{The group}
\emph{The core.} Let $R$ be the action of outer and middle turns on the corners, the twelve middle edge cubies (both stickers) and the six face centres; nonzero inner turns fix all of these. With $C$ the corner action, $|C|=3^7\,8!$ and $|\ker(R\to C)|=24\cdot12!\cdot2^{10}$; middle turns and their conjugates by single faces generate this kernel. The sign on middle edges equals $s_0s_H$ with $s_H$ the sign on face centres.

\emph{Extra centres.} For $1\le i\le N$ let $X_i$ be the $24$ centre stickers with absolute coordinates $\{0,i,N+1\}$. A depth-$i$ turn acts by a four-cycle, a middle turn by two four-cycles, a face by a four-cycle; so $\sgn X_i=s_0s_i$. Pairing positions by reversing the boundary coordinate, both inner types preserve the matching; with $K=C_2\wr S_{12}$, $\sigma,\tau$ the point and pair signs, and $M=\ker\sigma\cap\ker\tau$, the commutators of depth-$i$ and middle turns act only on $X_i$ and generate $M$, of order $2^{10}\,12!$, and for every face
\begin{equation}\label{eq:O3}
\langle M,\,fMf^{-1}\rangle=A_{24}.
\end{equation}
The normal closure of the nonzero inner generators is therefore all of $\ker(G\to R)$: it projects onto the corner kernel of the even cube and contains each independent $A_{24}$ on $X_i$. Uniform measure on a fixed core is the old uniform corner fibre times independent uniform $X_i$ with the required signs.

\subsection{Finite mixing in a shared background}
On a fixed finite group take private Poisson letters and independent background letters, each family symmetric; let $H$ be the normal closure of the private letters and $\mu$ the endpoint law given the background path. Two conditionally independent copies with the same background generate the full fibre product over $H$, whose uniform collision probability is $1/|H|$. If every positive generator rate is at least a fixed multiple of $\alpha$, then over a class interval of length $u$
\begin{equation}\label{eq:O4}
\E\,\chi^2(\mu\|\pi_{\mathrm{coset}})=|H|\Pr\{Y_1=Y_2\}-1\le C_1e^{-c_1\alpha u},
\end{equation}
because the pair is a symmetric random walk on the fibre product whose Dirichlet form dominates $\alpha$ times a fixed one, so its $L^2$ distance decays at rate at least $\alpha$ times a fixed gap; no commutation is needed. We use \eqref{eq:O4} (i) on the core with middle letters private and faces shared, $\alpha=\min(1,r)$; (ii) on (diagonal, wing, $X_i$) at one depth with depth letters private, faces and middle letters shared, $|H|=2a^3$, $\alpha=\min(1,r)$; (iii) in a face-free gap with only middle letters shared, $H=\{(g,x):g\in H_e,x\in K,\sigma(x)=\tau(x)=s_i(g)\}$, $\alpha=1$.

\subsection{Entropy and projections}
Conditional on both calendars the old coordinates have exactly their even-cube law, and the chain rule gives
\begin{equation}\label{eq:O5}
D_{\mathrm{odd}}(T\mid\cF,\mathcal Z)\le D_{\mathrm{even}}(T\mid\cF)+N\log a,
\end{equation}
which Proposition~\ref{prop:entropy} absorbs. For the projection estimates the record is enlarged: for $r\ge1$ disclose every leaf time in a cell containing a middle turn and refine the singleton prefix value to include the action on $X_i$ (still finitely many values); for $r\le1$ require hidden singleton cells to be free of faces and middle turns. Each costs $O(\Delta)$ per cell, the enlarged own output is fixed by the record, and since no middle letter acts on an old pair the two-copy discrepancy and \eqref{eq:centred}, \eqref{eq:centredslow} hold with changed constants. The backward integration of Proposition~\ref{prop:projection} charges each enlarged own output with \eqref{eq:O4}(ii). Middle letters commute with the pair projections and the extracted linked heat and act isometrically on enlarged own data, so Lemma~\ref{lem:matching} and \eqref{eq:energy} apply unchanged. This gives Proposition~\ref{prop:fastupper} for odd cubes.

\subsection{Rare faces}
In a long gap the dominating ideal law is uniform on the old inner group with independent uniform $X_i$ over the prescribed $M$-cosets. For one face, on the complement of constants and point sign,
\begin{equation}\label{eq:O6}
\|P_MR_fP_M\|\le q_*=\tfrac{43}{66}<\tfrac{15}{23}:
\end{equation}
$P_M$ is the sum of the four character projections of $K$ indexed by $1,\sigma,\tau,\sigma\tau$, the octagon argument of \S\ref{sec:spectral} kills cross terms and both $\tau$ slots, and the trivial slot is exactly the relation-four operator with norm $43/66$. Translations in $K$ commute with $P_M$, so after $j$ faces each $X_i$ has squared density norm at most $1+Cq_*^{2j}$, and \eqref{eq:idealnorm} acquires a factor $(1+Cq_*^{2j})^N\le1+O(N^{-1})$ for $j\ge J$. The rest of Proposition~\ref{prop:slowupper} is unchanged, with $H_*$ gaps and the stopping time $S=\max\{T_a,U_{J+k}/r+H_*\}$. Projecting onto the even cube gives the lower bounds with the same statistic $\Sigma$. Averaging over the middle calendar and adding the core error from \eqref{eq:O4}(i) at the deterministic time $T_0=\max\{LA,c_*\ell/(2r)\}\le W_N$ gives \eqref{eq:compare} for odd $n$. The parity character is $\chi=s_0s_H\prod_is_i$. If whole-cube rotations are identified, the step law projects to orbits under the rotation group $O$; a rigid quarter rotation is a product of $2N+3$ parallel turns, so each parity measure projects to the same uniform law, upper bounds descend by contraction, lower tests use the union of at most $24$ translates, and no parity adjustment is needed. This completes Theorems~\ref{thm:uniform}--\ref{thm:conditional} for odd sides.

\section{Forbidding the middle slices}\label{sec:nomiddle}
Delete the three middle layers. Then $\eta=0$, $m=N$, $r=Np/(1-p)$, the six face centres are fixed and the face path determines the corners and middle edges; the core has order $3^7\,8!\,12!\,2^{10}$. Write $(D,W,X)$ for diagonal centres, wings and extra centres at one depth and let $P$ average its inner subgroup on $\Omega=S_{24}^3$. The inner group has order $2^{22}\,12!$; with its conjugates by $f_1$ and $f_1f_2$ for the two prescribed faces it generates a group of order $(24!)^3/4$, equal to the kernel of $\sgn D$ and $(\sgn W)(\sgn X)$. Let $V$ be the complement of the span of the two sign functions, their product and the constants, $B_j=(PR_{f_1}P\cdots R_{f_j}P)|_V$, and $\lambda_0=-\lim_jj^{-1}\log\|B_j\|$, which exists a.s.\ by \cite{Kingman}.

On one $X$ sticker a transverse face moves just one of the four positions of an inner orbit; on the three functions odd under axis reversal the compressed matrix fixes the face axis and acts by $(3I+J_\pm)/4$ on the orthogonal plane, with determinant $5/8$. Hence $\|B_j\|\ge(5/8)^{j/3}$ and $0<\lambda_0\le\frac13\log\frac85$, i.e.\ $c_0=1/(2\lambda_0)\ge3/(2\log(8/5))=3.1914647\ldots>c_*$.

\emph{Lower bound.} In the ideal gap model, $4\chi^2(\nu_j\|\pi_j)=\|B_j\|_{HS}^2$, so $\|\nu_j-\pi_j\|_2=e^{-\lambda_0j+o(j)}$ a.s. At $j_-=\lfloor(1-\delta)c_0\ell\rfloor$ this is $N^{-1/2+\delta/2+o(1)}$, and earlier counts are no smaller. The Euclidean distance of the empirical distribution of the $N$ triples from uniform on their observable sign fibre, with threshold $N^{-1/2+\delta/4}$, separates the walk from Haar measure (variance $O(1/N)$ under both), without knowledge of the direction of the bias. For $r\le\ell^4/N$ the long-gap event holds and given faces the triples are independent.

\emph{Upper bound.} At $j_+=\lceil(1+\delta)c_0\ell\rceil$, $N\chi^2(\nu_{j_+}\|\pi_{j_+})=o_\Pr(1)$, and the relative pairs have already mixed since $c_0>c_*$. The entropy estimate \eqref{eq:O5} persists; in face-free gaps use the inner subgroup on triples, elsewhere \eqref{eq:O4} with private depth moves and shared faces. In \eqref{eq:idealnorm} the own factor becomes $[1+\chi^2(\nu_j\|\pi_j)]^N$. For $r\ge\ell^4/N$ the many-face argument is unchanged. Choosing $\delta$ below any fixed relative slack proves Theorem~\ref{thm:nomiddle}.

\begin{remark}[Conditional second moments]
For $r\ge1$, under either conditioning, the first class time $\sigma_y$ at which the conditional $L^2$ distance is at most $y$ satisfies $\sigma_y=\Theta(N)$ with high probability and $\sigma_y-\sigma_z=O_\Pr(1)$ for fixed $0<y<z$; the proof uses \eqref{eq:matching} on all nonempty supports grouped by maximum matching size, \eqref{eq:O4} on the empty support, and a restart at the stopping time $\sigma_z$. These facts are not used in the theorems.
\end{remark}

\section{Finite computations and open questions}\label{sec:finite}

\subsection{Conventions}
At a position $v$ with outward normal axis $\nu$, a mark on axis $i$ and level $d$ moves only positions with $v_i=d$: it rotates the other two coordinates by a signed quarter turn and interchanges the corresponding normal axes. For pair templates use magnitudes $1,2$ for two depths and $3$ for the boundary; the $48$ positions with absolute coordinates $\{1,2,3\}$ form two orbits of $24$. In the one-face suffix of Lemma~\ref{lem:finite2} the leaf mark is the negative quarter turn at level $-1$ on axis $0$, and the face is the negative quarter turn at level $-3$ on axis $1$. The two-face tour uses negative quarter turns at negative boundary levels on axes $0$ and $1$.

\subsection{What was computed}
All of the following were recomputed independently of the original draft, from a separate sticker model, using exact permutation groups (Schreier--Sims), exact rational arithmetic and integer character recursions.

\begin{center}
\small
\begin{tabular}{p{0.28\linewidth}p{0.62\linewidth}}
\toprule
Where used & Assertion \\
\midrule
Lemma~\ref{lem:finite}, \ref{lem:finite2} & $96$ nontrivial cross-depth commutators, each a pair of $3$-cycles, generating $\Delta$ of order $a$; $\langle\Delta,f^{-1}\Delta f\rangle$ of order $a^2$ for all $12$ faces; three alphabets generate a group of order $2a^2$; face-free alphabet with one-leaf conjugates, order $2a$; own inner order $2^{22}12!$; corner group $3^7\,8!$.\\
Lemma~\ref{lem:index} & All $2^{12}$ good-letter masks: minima $a/I_i$ as tabulated and $I_i^{12}\le a^i$.\\
\eqref{eq:ideal} & Character ratios at $(4,4,1^{16})$ over all $1575$ partitions of $24$: maximum nontrivial $|\chi/d|=15/23$ (standard and its sign twist), next $0.4150$.\\
\S\ref{sec:spectral}, \eqref{eq:O6} & Double-coset counts $n_{ks}$; $\max|z_4|=43/66$ over nontrivial irreducibles with $K$-fixed vectors.\\
\S\ref{sec:spectral} & Update formulas for $(a_j,b_j)$; both degree-$16$ polynomials have $153$ positive coefficients with minima $79/6875$ and $23/375$; odd-mode exponent by simulation $0.21508\in(\gamma/2,\,11/50]$.\\
\eqref{eq:trace31} & $426$ $W$-orbits of ordered wing triples ($36\times4$, $270\times16$, $120\times64$); remainder $4.19051\cdot10^{-4}$.\\
\eqref{eq:Qbound} & Census of all $256^4$ products $h_1k_1h_2k_2$ ($801$ identities); $\tr D^2$ maxima $9/32$, $51/256$, $11/64$; rank $13$ and $\tr D=5/4$ at $(13,1,1,1)$; ordered-pair spectrum; constants $1/26$, $0.2904$, $63/100$, $51/200$, top eigenvalue $0.6707$.\\
\S\ref{sec:odd} & $|C|=3^7\,8!$, $|\ker(R\to C)|=24\cdot12!\cdot2^{10}$, $|M|=2^{10}\,12!$, \eqref{eq:O3} for all faces.\\
\S\ref{sec:nomiddle} & Order $(24!)^3/4$ for the conjugated triple group, core $3^7\,8!\,12!\,2^{10}$, determinant $5/8$.\\
\bottomrule
\end{tabular}
\end{center}

\subsection{Open questions}
\begin{enumerate}[label=(\arabic*)]
\item \emph{The entropy window.} For the uniform walk the class-time error is $O(N\log\ell/\ell^2)$, covering both the location and the distance between two fixed levels. The optimal window, and whether there is a limiting profile, are open.
\item \emph{Untrimmed second moments.} The conditional $L^2$ transition has width $O_\Pr(1)$ along one calendar; a deterministic location would need control of its fluctuations across calendars.
\item \emph{Vanishing middle weight.} When the middle weight tends to zero, the time to randomize the matching competes with face gaps; a uniform interpolation between Theorems~\ref{thm:speed} and \ref{thm:nomiddle}, and the exact value of $\lambda_0$, are open.
\end{enumerate}

\end{document}